%% file: MAIN.tex
\documentclass[11pt, a4paper]{article}

\usepackage[utf8]{inputenc}
\usepackage[T1]{fontenc}
\usepackage{lmodern}

\usepackage[margin=1in]{geometry}
\usepackage{setspace}
\usepackage{titlesec}
\titleformat*{\section}{\large\bfseries\boldmath}
\titleformat*{\subsection}{\normalsize\bfseries\boldmath}
\titleformat*{\paragraph}{\normalsize\bfseries\boldmath}
\usepackage{amsmath, amssymb, amsthm, amsfonts, mathtools, xspace}
\usepackage{booktabs,microtype,needspace,placeins}
\allowdisplaybreaks

\usepackage{framed}
\usepackage{tcolorbox}
\usepackage{graphicx}
\usepackage{tikz}

\usepackage[authoryear,round]{natbib}

\definecolor{darkblue}{rgb}{0.0, 0.0, 0.55}
\usepackage[pagebackref=true, colorlinks=true, allcolors=darkblue]{hyperref}
\renewcommand*{\backref}[1]{}
\renewcommand*{\backrefalt}[4]{%
    \ifcase #1%
    \or #2%
    \else #2%
    \fi%
}

\makeatletter
\newtheoremstyle{smallcaps}
  {}
  {}
  {\itshape}
  {}
  {\scshape}
  {.}
  { }
  {}

\renewenvironment{proof}[1][\proofname]{\par
  \pushQED{\qed}%
  \normalfont \topsep6\p@\@plus6\p@\relax
  \trivlist
  \item[\hskip\labelsep
        \scshape
    #1\@addpunct{.}]\ignorespaces
}{%
  \popQED\endtrivlist\@endpefalse
}
\makeatother
\theoremstyle{smallcaps}
\newtheorem{theorem}{Theorem}[section]
\newtheorem{lemma}[theorem]{Lemma}

\newtheorem{claim}[theorem]{Claim}

\newcommand{\pr}[1]{\operatorname{Pr}\left[#1\right]}
\newcommand{\prpar}[1]{\operatorname{Pr}[#1]}
\newcommand{\prsub}[2]{\operatorname{Pr}_{#1}\left[#2\right]}
\newcommand{\prsubpar}[2]{\operatorname{Pr}_{#1}[#2]}

\newcommand{\ex}[1]{\mathbb{E}\left[#1\right]}
\newcommand{\exsub}[2]{\mathbb{E}_{#1}\left[#2\right]}
\newcommand{\exsubpar}[2]{\mathbb{E}_{#1}[#2]}

\newcommand{\expar}[1]{\mathbb{E}[#1]}

\newcommand{\ind}{\text{\usefont{U}{dsrom}{m}{n}1}}
\newcommand{\OPT}{\operatorname{OPT}}
\newcommand{\T}{\mathcal T}
\newcommand{\D}{\mathcal D}
\newcommand{\U}{\mathcal U}

\newcommand{\LP}{\mathrm{LP}}

\usepackage[normalem]{ulem}
\usepackage{xcolor}
\definecolor{jrpRevisionBlue}{RGB}{65,137,181}

\title{\boldmath\textbf{New Approximation Guarantees and Integrality Gaps \\ for Discrete-Time Joint Replenishment}}
\author{%
Ulysse Hennebelle\thanks{Cornell Tech, Cornell University. Email: \texttt{uh34@cornell.edu}.}%
\and 
Danny Segev\thanks{School of Mathematical Sciences, Tel Aviv University,
Tel Aviv 69978, Israel. Email: \texttt{segevdanny@tauex.tau.ac.il}. Research supported by Israel Science Foundation grant 767/26.}}
\date{}

\begin{document}

\maketitle
\thispagestyle{empty}

\begin{abstract}
\noindent The joint replenishment problem is one of the most fundamental models in deterministic inventory theory. Its discrete-time formulation has attracted sustained interest since the 1960s, giving rise to extensive literature on mixed-integer programming solutions, tailor-made algorithms for structured instances, practical heuristics, complexity results, and rigorous approximation guarantees. In the latter context, following a burst of exciting advances by Levi et al.~(MOR~2006), Levi et al.~(MS~2008), and Bie{\'n}kowski et al.~(SODA~2014), culminating in a polynomial-time $1.791$-approximation, further progress has not been witnessed. 

\medskip \noindent In this paper, we propose a new approach for lifting probabilistic LP-rounding ideas, originally developed in relation to the stylized ``deadline'' setting, to address arbitrary monotone holding costs. Our approach leads to a substantial improvement on state-of-the-art guarantees, approximating the general joint replenishment problem within a factor of \(\frac{e}{e-1} \approx 1.582\) of optimal, while providing the same upper bound on the integrality gap of its classical relaxation. In the opposite direction, we raise the currently best known lower bound on this gap from a computer-assisted \(1.245\) to a paper-verifiable \( \frac{ 7 }{ 5 }\). Our construction is inspired by sampling techniques for constraint satisfaction problems, allowing us to generate problem instances that exhibit useful pseudorandom properties.
\end{abstract}

\vspace{1em}

\newpage
\pagestyle{empty}
\tableofcontents
\newpage


\pagestyle{plain}
\pagenumbering{arabic}
\input{TEX-Intro}
\input{TEX-Algorithm}
\input{TEX-Analysis-ALG}
\input{TEX-Integrality-Gap-Path-Sampling}

\phantomsection
\addcontentsline{toc}{section}{References}
\bibliographystyle{plainnat}
\bibliography{BIB-JRP}

\addtocontents{toc}{\protect\setcounter{tocdepth}{2}} 
\appendix
\input{TEX-Appendix}

\end{document}

%% file: TEX-Intro.tex
\section{Introduction}\label{sec:intro}

The joint replenishment problem has long served as a cornerstone computational question in deterministic inventory theory. At a high level, models falling into this framework ask how a firm should coordinate its orders when multiple items share a joint ordering cost. In the discrete-time setting we study, the per-period demand for each item across a finite planning horizon is known in advance, and every demand must be met by its due date. Order quantities are unrestricted, allowing the firm to cover several periods' requirements for an item with a single setup, at the expense of holding inventory units ordered ahead of time. Here, the potential savings on joint orders depend on how different item schedules are mutually synchronized, leading to a delicate tradeoff between such savings and adhering to the optimal replenishment schedule of each item in isolation. The planner must therefore choose both the joint ordering dates and the items to include on each date so as to minimize total ordering and holding costs.

\paragraph{History and background.} The discrete-time formulation has attracted sustained interest since the 1960s, with the classic work of \citet{Zangwill1966} and \citet{Veinott1969} studying  multiperiod inventory models that accommodate shared setups. \citet{Kao1979} and \citet{Silver1979} subsequently developed dynamic programming approaches for coordinating item schedules in the presence of  time-varying demands. From a theoretical perspective, joint replenishment has accumulated an extensive body of work, primarily focusing on mixed-integer programming formulations, tailor-made algorithms for structured instances, complexity results, and rigorous approximation guarantees. For further background on these developments, readers are referred to selected survey papers \citep{KuikSalomonVanWassenhove1994, JansDegraeve2008, RobinsonNarayananSahin2009, SuwondoYuliando2012, PengWangWang2022}, the textbook introduction by \citet[Sec.~8.3]{SimchiLeviChenBramel2014}, and additional book chapters discussing shared setups in production planning \citep{BitranTirupati1993, PochetWolsey2006, GrahlMinnerRothlauf2008}.

\paragraph{Outline.} Moving forward, Section~\ref{sec:model} provides a formal mathematical description of the discrete-time joint replenishment problem. In Section~\ref{sec:previous}, we review known hardness results and approximation guarantees. Section~\ref{sec:contribution} presents our new approach to the design of approximation algorithms in this context, leading to substantial improvements on state-of-the-art guarantees. In the opposite direction, we construct a new family of pseudorandom problem instances, utilized to derive improved  lower bounds on the integrality gap of the classical LP relaxation.

\subsection{Model formulation}\label{sec:model}

In the discrete-time joint replenishment problem, we wish to coordinate the ordering decisions of $n$ distinct items over a planning horizon consisting of $T$ periods, indexed by $\T=\{1,\ldots,T\}$. Specifically, each item $i\in[n]$ is associated with a set of demand periods $\D_i\subseteq\T$, where, without loss of generality, one unit of this item is required in each period $t\in\D_i$. For ease of notation, we make use of $\D = \{ (i,t): i\in[n], t\in\D_i \}$ to designate the overall collection of demands, which are assumed to be known in advance.

\paragraph{Ordering and holding costs.} In any given period, we may place a joint order for an arbitrary subset of items. An order consisting of the items in $I\subseteq[n]$ incurs a setup cost of $K_0+\sum_{i\in I}K_i$, regardless of the quantities ordered. Here, $K_0\geq 0$ stands for the joint setup cost, common to all items, whereas $K_i\geq 0$ is the setup cost incurred for including item $i$ in this order. 
Since order quantities are unrestricted, a single order of item $i$ in period $s$ can be utilized to meet any number of its demands in periods $s,\ldots,T$. However, the resulting savings in setup costs are counterbalanced by the cost of carrying inventory. Specifically, each demand $(i,t)\in\D$ has to be met in full by period $t$, incurring a holding cost of $H^i_{s,t}$ when the corresponding unit is ordered in period $s\leq t$. Our only assumption in this regard is that $H^i_{1,t} \geq H^i_{2,t} \geq \cdots \geq H^i_{t,t} \geq 0$ for every fixed demand $(i,t)\in\D$, i.e., holding costs cannot increase as the order date approaches the due date in question. In particular, even for a single item, the holding costs associated with different demands may be completely unrelated.

\paragraph{Replenishment policies.} Given these input parameters, a joint replenishment policy $(S,A)$ will be specified by two ingredients:
\begin{itemize}
    \item A warehouse calendar $S\subseteq\T$, designating the periods in which joint orders are placed.

    \item A collection $A=(A_1,\ldots,A_n)$ of item calendars, where $A_i\subseteq S$ specifies the joint orders in which item $i$ participates.
\end{itemize}
We say that a replenishment policy $(S,A)$ is feasible when $A_i\cap[1,t]\neq\emptyset$ for every demand $(i,t)\in\D$. Equivalently, for each item $i$ with $\D_i\neq\emptyset$, we are required to place an order no later than its first demand period, $\min\D_i$. By the monotonicity of our holding costs, we may assume without loss of generality that each demand $(i,t)$ is supplied by the last order of item $i$ up to and including period $t$, whose timing will be denoted by $\sigma(A_i,t)=\max(A_i\cap[1,t])$. 

\paragraph{Objective function.} Putting the above components together, we can  express the total cost of any feasible replenishment policy $(S,A)$ as
\[
    C(S,A) ~~=~~ K_0\cdot |S|
    + \sum_{i\in[n]} K_i\cdot |A_i|
    + \sum_{(i,t)\in\D} H^i_{\sigma(A_i,t),t} .
\]
Our objective is to identify a feasible replenishment policy $(S,A)$ whose total cost $C(S,A)$ is minimized, and we denote this minimum by $\OPT$.

\subsection{Previous work} \label{sec:previous}

In what follows, we first review hardness results and integrality gap lower bounds. We then trace the development of approximation algorithms for the general problem formulation and its deadline variant, highlighting how progress on the latter led to the currently best known performance guarantee for general holding costs.

\paragraph{Computational intractability.} \citet{ArkinJonejaRoundy1989} proved that discrete-time joint replenishment is strongly NP-hard even with linear holding costs. In the deadline version of this problem (henceforth, JRPD), each demand specifies a window \([r,t]\) in which its item must be ordered, and our objective is to minimize total joint and item ordering costs. \citet{BecchettiEtAl2009} established strong NP-hardness for JRPD through an equivalent packet aggregation problem. \citet{NonnerSouza2009} showed that, even when each item has at most three demands, joint replenishment with linear holding costs is NP-hard and, for the first time, that JRPD is APX-hard. Subsequently,  \citet{BienkowskiEtAl2015} proved that JRPD remains APX-hard when all windows have uniform lengths, all setup costs are equal, and each item has at most four demands. Since monotone holding costs can enforce a demand window by assigning zero cost within it and a sufficiently large penalty for earlier service, this APX-hardness result immediately extends to the general joint replenishment problem.

\paragraph{The LP relaxation and its integrality gap.} From an algorithmic perspective, the classical LP relaxation, whose specifics are presented in Section~\ref{sec:intervals}, underlies all approximation guarantees proposed thus far for the general discrete-time formulation. To better understand the absolute limit of this mechanism, \citet{LeviRoundyShmoys2006} reported a family of instances for which the ratio of the integral optimum to the fractional optimum approaches \(1.23\), citing their earlier working paper for this construction \citep{RoundyLeviShmoys2003}. For the more structured setting of JRPD, \citet{BienkowskiEtAl2015} established an analytical lower bound of \( \frac{ 1+\sqrt{2} }{ 2 } \approx 1.207\), which was raised to \(1.245\) through a computer-assisted proof. Interestingly, they obtained a lower bound of \( \frac{ 6 }{ 5 }\) even when all demand windows have uniform lengths. 

\paragraph{Early approximation algorithms.} Early worst-case analyses, such as those of \citet{Iyogun1987} and \citet{Joneja1990}, treated time-invariant cost parameters, whereas \(\epsilon\)-optimal schedules were obtained by \citet{FedergruenTzur1994} under uniform constant bounds on costs and demands. For arbitrary monotone holding costs, \citet{LeviRoundyShmoys2006} proposed the first polynomial-time constant-factor approximation. Their primal-dual algorithm scans backward through time, opening tentative orders when demand budgets cover holding costs together with item and joint setup costs. They then prune this intermediate schedule and add item orders when needed, so that each demand contributes to at most two orders, yielding a factor of \(2\) without solving the linear relaxation. Subsequently,  \citet{LeviRoundyShmoysSviridenko2008} rounded an optimal LP solution for the more general one-warehouse multi-retailer problem. They select warehouse dates by placing a randomly shifted grid on the cumulative fractional warehouse openings. Specifically for joint replenishment, their two-sided rule pushes tentative item orders to the neighboring warehouse dates on both sides. Their one-sided rule opens warehouse orders more frequently and pushes tentative item orders only to later dates, with tighter bounds on item ordering and holding costs. Selecting the better schedule guarantees a \(1.8\)-approximation for both models considered. Moreover, this approach can be derandomized by enumerating the resulting warehouse calendars and solving a separate lot-sizing problem for each item.

\paragraph{From deadlines to general holding costs.} In relation to JRPD, \citet{NonnerSouza2009} devised a \( \frac{ 5 }{ 3 }\)-approximation by randomized LP rounding. In this framework, joint orders are randomly spaced along the cumulative fractional warehouse openings, with the mean spacing controlling joint ordering costs. To bound item ordering costs, their tally game measures the expected shortfall just before the sum of independent spacings first exceeds a given target. In work first presented at ICALP 2013, \citet{BienkowskiEtAl2015} improved the above-mentioned ratio to \( \frac{ e }{ e-1 } \approx 1.582\) with log-uniform spacings and then to \(1.574\) by refining their distribution. This analysis relies on each demand window containing a full unit of fractional item orders; by contrast, with general holding costs, the dates on which a demand is inexpensive to serve may carry only a small fraction of a unit. To circumvent this obstacle, after reversing time to our due-date convention, \citet{BienkowskiEtAl2014} scaled up LP openings by a random factor and, for each demand, worked backward from its due date until the scaled openings for its item totaled at least one.  They mixed deadline rounding on the resulting windows with the one-sided and two-sided push algorithms of \citet{LeviRoundyShmoysSviridenko2008}. Along with a sharper analysis of the one-sided push procedure, they established a factor of \(1.791\) for this combination, standing as the currently best known approximation guarantee for general monotone holding costs.

\subsection{Main results} \label{sec:contribution}

In this paper, we propose a new approach for lifting deadline-related probabilistic rounding to address arbitrary monotone holding costs, thereby attaining an approximation guarantee of \(\frac{e}{e-1} \approx 1.582\) for the general joint replenishment problem. As outlined below, our algorithm applies a randomized spacing rule directly to the fractional warehouse openings. Once we have chosen warehouse dates, we independently compute an optimal calendar for each item. Novel analytical ideas allow us to bound its expected cost directly against the optimal value of the classical LP relaxation, providing the same upper bound on its integrality gap. In the opposite direction, we raise the existing lower bound on this gap to a paper-verifiable \( \frac{ 7 }{ 5 }\). Our construction is inspired by sampling techniques for constraint satisfaction problems, allowing us to generate problem instances that exhibit useful pseudorandom properties.

\paragraph{Main result 1: Improved approximation guarantee.} In Sections~\ref{sec:relaxation}--\ref{sec:analysis}, as in earlier rounding algorithms, we arrange fractional warehouse openings along a line and place a joint order in each period receiving a random mark. The gaps between successive marks are independent copies of a log-uniform random variable on \([\frac{1}{e},1]\), originally studied by \citet{BienkowskiEtAl2015} for JRPD. Independently of these gaps, we draw the first mark \(D_0\) from a separate distribution to ensure that the distance from any fixed point on the line to the next mark has the same distribution as \(D_0\). With this initialization step and a mean gap of \(1-\frac{ 1 }{ e } \), placing a joint order in each marked period costs, in expectation, at most \(\frac{e}{e-1}\) times the fractional joint setup cost. The crux of our analysis resides in showing that, when each item orders optimally on these randomly generated dates, the same factor bounds the expected sum of item setup and holding costs relative to their combined fractional value, yielding the following performance guarantee.

\begin{theorem}\label{thm:main}
With arbitrary monotone holding costs, the discrete-time joint replenishment problem can be approximated in polynomial time within a factor of \(\frac{e}{e-1} \approx 1.582\).
\end{theorem}

\paragraph{Main result 2: Integrality gap.} In Section~\ref{sec:integrality_gap}, we construct JRPD instances spanning $M$ months of $D$ days each. Here, every item is associated with an increasing list of months, with each block of $D-1$ consecutive listed dates defining a service window. On the one hand, we show that fractional openings of $\frac{1}{D-1}$ on the days of its listed months suffice to cover every window. On the other hand, given an integral schedule, let us mark one order of each item in each of its listed months. Then, whenever consecutive listed months are marked on nondecreasing day numbers, an additional item order is forced strictly between these marks. Given this gadget, we adapt randomized sampling methods for ordering and phylogenetic constraint satisfaction problems \citep{GuruswamiHMRC11,ChatziafratisM23} to obtain pseudorandom lists of expected length $D$ for which every common marking yields at least $\frac{D-1}{2}$ such pairs in expectation. By sampling these lists as paths in a directed acyclic graph, we show that allowing different items to mark different days decreases this bound by at most $\frac{D}{4M}$ per joint order over and above one per month. With this joint setup cost and list probabilities as item setup costs, every integral schedule costs at least $\frac{7D}{4}-O(1)$, while there exists a fractional schedule with cost at most $\frac{5D}{4}+O(1)$, leading to the next bound.

\begin{theorem} \label{thm:integrality_gap}
The integrality gap of~\eqref{eq:lp} is at least \(\frac{7}{5}\), even for instances encoding JRPD.
\end{theorem}

\paragraph{Acknowledgments.} We thank ChatGPT Astra~6.2 for discussions that helped us improve our earlier approximation guarantee of $\frac{ 1 + \sqrt{5} }{ 2 } \approx 1.618$ to the one stated in Theorem~\ref{thm:main}. We are also grateful for the model's assistance in polishing our work.

%% file: TEX-Algorithm.tex
\section{The Classical LP and Our Rounding Algorithm}\label{sec:relaxation}

In this section, we present the LP-rounding algorithm underlying Theorem~\ref{thm:main}. Suppose that we have already decided when to place joint orders. Which items should be included in each order? Since the joint ordering cost is now fixed, we can independently  determine for each item the cheapest way of meeting its demands, restricted to these ordering dates. Thus, it suffices to round the fractional warehouse openings of an optimal LP solution. To this end, we represent successive periods by consecutive segments of a line, each of length equal to the corresponding fractional opening. We then generate a random sequence of marks along this line, placing a joint order in each period whose segment contains at least one mark.

\paragraph{Outline.} In Section~\ref{sec:intervals}, we present the classical LP relaxation, whose optimal value will serve as a lower bound on $\OPT$. In Section~\ref{sec:windows}, we express the additional holding cost incurred by serving a demand ahead of its due date in terms of penalties for missing certain service intervals. We then utilize these penalties to rewrite the LP objective and to determine an optimal calendar for each item once the warehouse calendar is fixed. In Section~\ref{sec:random-variables}, we explain how to generate a sequence of random marks so that both the expected number of marks in any given interval and the probability of having at least one mark in this interval depend only on its length. Finally, in Section~\ref{sec:renewal}, we describe our rounding algorithm and establish its feasibility.

\subsection{The classical LP relaxation}\label{sec:intervals}
For the purpose of lower-bounding $\OPT$, we employ the classical service-assignment relaxation. Specifically, for every period $s\in\T$, let $x_s$ denote the fractional warehouse opening and let $y_s^i$ denote the fractional opening of item $i\in[n]$. In addition, for each demand $(i,t)\in\D$ and period $s\leq t$, let $z_{s,t}^i$ be the fraction of this demand supplied from period $s$. With this notation, we obtain the following relaxation:
\begin{equation*}\tag{LP}\label{eq:lp}
\begin{array}{@{}l@{\quad}l@{\qquad}l@{}}
    \min & \multicolumn{2}{@{}l@{}}{\displaystyle
        K_0\cdot\sum_{s\in\T}x_s
        +\sum_{i\in[n]} K_i\cdot\sum_{s\in\T}y_s^i
        +\sum_{(i,t)\in\D}\sum_{s=1}^t H^i_{s,t} z_{s,t}^i} \\[2ex]
    \text{s.t.} & \displaystyle\sum_{s=1}^t z_{s,t}^i=1
        & \forall\,(i,t)\in\D  \\[1.5ex]
    & 0\leq z_{s,t}^i\leq y_s^i \qquad
        & \forall\,(i,t)\in\D,~s\in[t]  \\[.5ex]
    & 0\leq y_s^i\leq x_s
        & \forall\,i\in[n],~s\in\T  \\[.5ex]
    & 0\leq x_s\leq 1
        & \forall\,s\in\T 
\end{array}
\end{equation*}
Here, the first set of constraints ensures that each demand is met by its due date. By the next two sets of constraints, the fraction of demand $(i,t)$ supplied from period $s$ is upper-bounded by the opening of item $i$ in this period, which in turn cannot exceed the warehouse opening. It is important to mention that the constraint $z_{s,t}^i\leq y_s^i$ applies to each demand {separately}. For instance, a single opening of $y_s^i=\frac{1}{2}$ allows us to supply one half of {every} demand for item $i$ due in periods $s,\ldots,T$.

From this point on, let $(x^*,y^*,z^*)$ be an optimal solution to~\eqref{eq:lp}, whose value will be designated by $\LP^*$. To better understand why $\LP^*\leq\OPT$, let us consider an arbitrary feasible policy $(S,A)$ and construct a corresponding integral solution to~\eqref{eq:lp} by setting
\[
    x_s ~~=~~ \ind\{s\in S\} ,
    \qquad
    y_s^i ~~=~~ \ind\{s\in A_i\},
    \qquad\text{and}\qquad
    z_{s,t}^i ~~=~~ \ind\{s=\sigma(A_i,t)\} .
\]
Since $(S,A)$ is feasible, for every demand $(i,t)\in\D$ there is exactly one period $s\in[t]$ for which $z_{s,t}^i=1$, namely, the last ordering period of item $i$ up to and including period $t$. Moreover, since $\sigma(A_i,t)\in A_i$, we have $z_{s,t}^i\leq y_s^i$, whereas $A_i\subseteq S$ implies that $y_s^i\leq x_s$. Thus, $(x,y,z)$ is a feasible solution to~\eqref{eq:lp} and its objective value is precisely $C(S,A)$. In particular, by applying this construction to an optimal policy, we obtain $\LP^*\leq\OPT$.

\subsection{Holding cost representation: Service intervals and their penalties}\label{sec:windows}

\paragraph{Terminology and notation.} With general monotone holding costs, there could be as many as $t$ distinct costs for serving each demand $(i,t)$. Can we still express the cost of an item calendar in terms of the intervals it meets? To usefully address this question, let us fix $2\leq r\leq t$ and examine the effect of supplying demand $(i,t)$ from period $r-1$ instead of period $r$. The additional holding cost we incur is $H^i_{r-1,t}-H^i_{r,t}$. In fact, this difference is part of our holding cost whenever the last order of item $i$ by period $t$ precedes $r$ or, equivalently, whenever our item calendar $A_i$ {misses} the interval $[r,t]$, in the sense that $A_i\cap[r,t]=\emptyset$.

Motivated by this observation, let $\U_i=\{[r,t]:t\in\D_i, r\in[t]\}$ be the collection of {service intervals} of item $i$. Then, the {penalty} $\pi_U^i$ for missing $U=[r,t]\in\U_i$ is defined as 
\[ \pi_U^i ~~=~~
    \begin{cases}
        K_i , & r=1  \\
        H^i_{r-1,t}-H^i_{r,t} , \quad & 2\leq r\leq t 
    \end{cases}\]
It is easy to verify that $H^i_{s,t} = H^i_{t,t}+\sum_{r=1}^t \pi^i_{[r,t]}\cdot\ind\{s<r\}$, since this sum telescopes to $H^i_{s,t}-H^i_{t,t}$ for every $s\in[t]$. Noting that the term corresponding to $r=1$ always vanishes, our choice of $\pi^i_{[1,t]}=K_i$ will come into play only when optimizing item calendars below.

\paragraph{Penalty representation of $\LP^*$.} For our optimal solution $(x^*,y^*,z^*)$, what would be the fractional analogue of missing $U=[r,t]$? To answer this question, let us average the preceding identity for $H^i_{s,t}$ over all $s\in[t]$, with weights $z_{s,t}^{i,*}$. In taking this average, we replace the indicator $\ind\{s<r\}$ by the fraction $q_U^{i,*}  =  \sum_{s=1}^{r-1} z_{s,t}^{i,*}$ of demand $(i,t)$ supplied prior to period $r$. Moreover, this quantity can be related to the fractional openings in $U$ by observing that 
\[
    \sum_{s=r}^t x_s^* ~~\geq~~ y^{i,*}(U)
    ~~\geq~~ \sum_{s=r}^t z_{s,t}^{i,*} ~~=~~ 1-q_U^{i,*} ,
\]
where $y^{i,*}(U)$ stands for $\sum_{s=r}^t y_s^{i,*}$; both inequalities follow from~\eqref{eq:lp}. Thus, letting $C_{\rm base}=\sum_{(i,t)\in\D}H^i_{t,t}$ and summing over all demands, we can express the optimal value of~\eqref{eq:lp} as
\begin{equation}\label{eq:lp-holding}
    \LP^* ~~=~~ K_0\cdot\sum_{s\in\T}x_s^*+C_{\rm base}
     +\sum_{i\in[n]}\left(K_i y^{i,*}(\T)+\sum_{U\in\U_i}\pi_U^i q_U^{i,*}\right) .
\end{equation}

\paragraph{Which variables should be rounded?} Suppose that  $x^*$ has already been rounded into a warehouse calendar $S$. Interestingly, there is no need to round the fractional item openings $y_s^{i,*}$. Indeed, once $S$ is fixed, we can optimize the item calendars independently of one another, since the joint setup cost $K_0\cdot|S|$ has already been incurred. Specifically, assuming that every item $i$ admits a feasible calendar in $S$, we are left with the following single-item lot-sizing problem:
\begin{equation*}\tag{LS}\label{eq:single-item}
    \OPT_i^{\rm LS}(S) ~~=~~ \sum_{t\in\D_i} H^i_{t,t}
    + \min_{A_i\subseteq S}\left\{
        K_i\cdot |A_i|+\sum_{\substack{U\in\U_i:\\ A_i\cap U=\emptyset}} \pi^i_U
    \right\} .
\end{equation*}
To see why, consider any feasible calendar $A_i \subseteq S$. Substituting $s=\sigma(A_i,t)$ into our identity for $H^i_{s,t}$ implies $\ind\{s<r\}=\ind\{A_i\cap[r,t]=\emptyset\}$, meaning that the sum of penalties in~\eqref{eq:single-item} precisely accounts  for the holding cost over and above $\sum_{t\in\D_i}H^i_{t,t}$.

Why are we allowing~\eqref{eq:single-item} to minimize over {all} subsets of $S$ rather than over feasible subsets? If $A_i$ is infeasible, it misses $[1,t_i]$, where $t_i=\min\D_i$ is the earliest demand period of item $i$. By adding any date in $S\cap[1,t_i]$, we obtain a feasible calendar at an additional setup cost of $K_i$. In turn, we save the penalty $K_i$ for missing $[1,t_i]$, without incurring any new penalties. For polynomial-time algorithms that solve~\eqref{eq:single-item} to optimality, we refer the reader to \citet{WagnerWhitin1958}, \citet{barany1984uncapacitated}, and \citet{bertsimas1999dependent}.

\subsection{The marking-process random variables}\label{sec:random-variables}

As explained at the outset of this section, our rounding algorithm places a joint order in each period whose corresponding segment contains at least one mark. In what follows, we first specify the distribution of the gaps between successive marks. We then explain how to choose the very first mark so that the distance from any fixed point to the next mark has one and the same distribution.

\paragraph{The gap between successive marks.} Let $M_1<M_2<\cdots$ be our random sequence of marks on the nonnegative real line. Following \citet{BienkowskiEtAl2015}, we generate the gaps $\Delta_j=M_{j+1}-M_j$ between successive marks as independent copies of a log-uniform random variable $\Delta$. Specifically, letting $V$ be uniformly distributed over $[0,1]$, we set $\Delta=e^{-V}$. As such, it is easy to verify that $\prpar{\Delta\leq x}=1+\ln x$ for every $x\in[\frac{1}{e},1]$, implying that the density of $\Delta$ over this interval is $f_{ \Delta }(x ) = \frac{1}{x}$ and that $\mu=\expar{\Delta}=1-\frac{1}{e}$.

\paragraph{The location of the first mark.} Let $D_0$ denote the location of our first mark, $M_1$. How should we choose its distribution so that the probability of having at least one mark in any interval $(p,p+h]$ depends only on $h$? For our purposes, independently of all subsequent gaps, we set $D_0=WR$, where $W$ and $R$ are independent uniform draws from $[0,1]$ and $[\frac{1}{e},1]$, respectively. We remark that our choice of $D_0$ corresponds to the classical initialization of a renewal process in equilibrium. This way, for every $h\geq 0$, the cumulative distribution function of $D_0$ is given by 
\begin{align}
    F_{D_0}(h)
    ~~=~~ \pr{D_0\leq h} &~~=~~ \pr{WR\leq h}
    ~~=~~ \frac{1}{1-1/e}\cdot\int_{1/e}^1 \pr{Wr\leq h} dr \notag\\
    & \qquad \qquad =~~ \frac{1}{\mu}\cdot\int_{1/e}^1 \min\{r,h\}\cdot f_\Delta(r) dr ~~=~~ \frac{\expar{\min\{\Delta,h\}}}{\mu}
     .
    \label{eq:forward}
\end{align}
Here, the second line is obtained by recalling that $W$ is uniformly distributed over $[0,1]$, that $\mu=1-\frac{1}{e}$, and that $f_\Delta(r)=\frac{1}{r}$ for every $r\in[\frac{1}{e},1]$. 

\paragraph{The number and location of marks.} In analyzing our rounding algorithm, we will make use of two properties of the sequence $M_1<M_2<\cdots$. First, to account for the expected joint ordering cost, we will be interested in the expected number of marks falling in any given interval $(p,p+h]$. Second, to account for the combined setup and holding costs of each item, we will be interested in the distance $D_p$ from any fixed point $p\geq 0$ to the first mark strictly to its right. The next lemma, whose proof is provided in Appendix~\ref{app:proof_lem_fixed-wait}, shows that the expected number of marks in $(p,p+h]$ is proportional to the length of this interval and that $D_p$ is distributed identically to $D_0$. In particular, returning to the question that motivated our choice of the first mark, the probability of having at least one mark in $(p,p+h]$ is precisely $F_{D_0}(h)$, regardless of $p$.

\begin{lemma}\label{lem:fixed-wait}
For every $p,h\geq 0$, the expected number of marks in $(p,p+h]$ is $\frac{h}{\mu}$. Moreover, $\prpar{D_p\leq h}=F_{D_0}(h)$.
\end{lemma}

\subsection{The rounding algorithm}\label{sec:renewal}\label{alg:main}

As explained in Section~\ref{sec:windows}, once the warehouse calendar has been determined, we can efficiently compute an optimal calendar for each item, independently of all others. Consequently, our main question is how to utilize the sequence of marks introduced in Section~\ref{sec:random-variables} to round the fractional warehouse openings into a warehouse calendar. 

\paragraph{Step 1: Constructing the warehouse line.} We begin by solving~\eqref{eq:lp} to optimality, obtaining a fractional solution $(x^*,y^*,z^*)$. In order to represent the fractional warehouse openings along a line, for every period $s\in\T$, let $X_s=\sum_{j=1}^s x_j^*$ be the cumulative warehouse opening up to and including this period, with the convention that $X_0=0$. With this notation, we refer to the interval $(0,X_T]$ as the {warehouse line}, on which each period $s\in\T$ is associated with the segment $(X_{s-1},X_s]$, whose length is precisely $x_s^*$. In this way, any interval of periods $[r,t]$ corresponds to a single segment, $(X_{r-1},X_t]$, whose length is given by the total fractional warehouse opening over these periods.

\paragraph{Step 2: Selecting the warehouse calendar.} Next, we generate the sequence of marks $M_1<M_2<\cdots$ according to the random experiment described in Section~\ref{sec:random-variables}, stopping upon encountering the first mark strictly to the right of $X_T$. We place a joint order in each period whose corresponding segment contains at least one mark. Formally, for any point $m\in(0,X_T]$, let $\tau(m)$ be the unique period $s\in\T$ for which $X_{s-1}<m\leq X_s$. With this notation, our warehouse calendar is given by $S = \{ \tau(M_j) : 0<M_j\leq X_T\}$. It is important to note that, since the gaps between successive marks can be smaller than the fractional opening of any given period, several marks may fall within the segment corresponding to this period. In this case, we still place a single joint order.

\paragraph{Step 3: Selecting the item calendars.} As explained in Section~\ref{sec:windows}, for every item $i\in[n]$, we are now left with the single-item lot-sizing problem~\eqref{eq:single-item}, where the permissible ordering dates are precisely those in $S$. Accordingly, for every item $i\in[n]$, we compute an optimal feasible calendar $A_i\subseteq S$ for~\eqref{eq:single-item}. As shown below, our choice of the warehouse calendar $S$ guarantees the existence of such a calendar for every item. Finally, letting $A=(A_1,\ldots,A_n)$, we return the joint replenishment policy $(S,A)$.

\paragraph{Feasibility.} To establish the feasibility of our policy, it suffices to show that, for every demand $(i,t)\in\D$, our warehouse calendar includes at least one ordering date no later than period $t$. To this end, recall that by the constraints of~\eqref{eq:lp},
\[
    X_t ~~=~~ \sum_{s=1}^t x_s^*
    ~~\geq~~ \sum_{s=1}^t y_s^{i,*}
    ~~\geq~~ \sum_{s=1}^t z_{s,t}^{i,*}
    ~~=~~ 1 .
\]
In other words, the segment of the warehouse line corresponding to the first $t$ periods is of length at least $1$. By our choice of the first mark, $0<M_1\leq 1$ almost surely, implying that $M_1\in(0,X_t]$. Consequently, even the very first joint order we place occurs no later than period $t$, as desired.

Finally, we observe that, since $x_s^*\leq 1$ for every period $s\in\T$, the overall length of the warehouse line is $X_T\leq T$. In addition, by construction, any two successive marks are at least $\frac{1}{e}$ apart. Consequently, we generate only $O(T)$ marks prior to encountering the first one strictly to the right of $X_T$.

%% file: TEX-Analysis-ALG.tex
\section{Analysis of the Rounding Algorithm}\label{sec:analysis}

This section is dedicated to deriving   Theorem~\ref{thm:main}, arguing that the joint replenishment problem can be approximated within a factor of \(\frac{e}{e-1}\). We remind the reader that, given the random warehouse calendar $S$, we compute an optimal calendar for each item by solving~\eqref{eq:single-item}. Hence, recalling that $\mu=1-\frac{1}{e}$, our objective is to show that the resulting replenishment policy $(S,A)$ has an expected total cost of
\[
    \ex{C(S,A)} ~~=~~  K_0\cdot\ex{|S|}+\sum_{i\in[n]}\ex{\OPT_i^{\rm LS}(S)}
    ~~\leq~~ \frac{ 1 }{ \mu } \cdot \LP^* .
\]

\paragraph{Outline.} In Section~\ref{sec:analysis-overview}, we first account for the expected joint ordering cost and then explain the main ideas underlying our analysis of the combined setup and holding costs of each item. In Section~\ref{sec:interval-charges}, we make these ideas precise by shortening the service intervals of this item and assigning a charge to each such interval. We derive our final approximation guarantee by means of two lemmas relating these charges to the fractional item openings and holding costs, respectively. Sections~\ref{sec:sharing} and~\ref{sec:projection} are devoted to proving these lemmas.

\subsection{Technical overview}\label{sec:analysis-overview}

\paragraph{Joint ordering cost.} What is the probability of placing a joint order in period $s\in\T$? As explained in step~2, our construction guarantees that $s\in S$ precisely when the segment $(X_{s-1},X_s]$ contains at least one mark. By Lemma~\ref{lem:fixed-wait}, the expected number of marks in this segment is $\frac{ X_s-X_{s-1} }{ \mu }= \frac{ x_s^* }{ \mu }$. Since only one joint order could be placed in period $s$ even when this segment contains several marks, $\prpar{s\in S}\leq \frac{ x_s^* }{ \mu }$. Consequently, by summing over all periods, we end up with an expected joint ordering cost of
\[
    K_0\cdot\ex{|S|} ~~=~~  K_0\cdot\sum_{s\in\T}\pr{s\in S}
    ~~\leq~~ \frac{ K_0 }{ \mu } \cdot\sum_{s\in\T} x_s^* .
\]

\paragraph{Setup and holding costs of a single item.} Let us now fix an item $i\in[n]$. For every demand $(i,t)$, we incur a holding cost of at least $H^i_{t,t}$, regardless of when this item is ordered. Since $\sum_{t\in\D_i}H^i_{t,t}$ is also part of the fractional holding cost of item $i$, as shown in~\eqref{eq:lp-holding}, we can set this amount aside and focus on the remaining cost of this item. Specifically, in the remainder of this section, we prove that
\begin{equation} \label{eqn:bound_OPT_LSi}
\ex{\OPT_i^{\rm LS}(S)}-\sum_{t\in\D_i}H^i_{t,t}
    ~~\leq~~ \frac{ 1 }{ \mu} \cdot \left( K_i y^{i,*}(\T)+\sum_{U\in\U_i}\pi_U^i q_U^{i,*} \right) .    
\end{equation}
To see why these two bounds suffice to establish the desired approximation guarantee, recall that given the warehouse
calendar $S$, our algorithm computes an optimal calendar for each item. Consequently,
\begin{align*}
\ex{C(S,A)} &~~=~~ K_0\cdot\ex{|S|}+\sum_{i\in[n]}\ex{\OPT_i^{\rm LS}(S)}\\
&~~\leq~~ \frac{ K_0 }{ \mu } \cdot\sum_{s\in\T} x_s^* + \sum_{(i,t)\in\D}H^i_{t,t}  + \frac{ 1 }{ \mu } \cdot \sum_{i\in[n]}\left(K_i y^{i,*}(\T)+\sum_{U\in\U_i}\pi_U^i q_U^{i,*}\right) \\
&~~=~~ \frac{ 1 }{ \mu } \cdot \LP^* + \left(1 - \frac{ 1 }{ \mu } \right) \cdot C_{\rm base} \\
&~~\leq~~ \frac{ 1 }{ \mu } \cdot \LP^*,
\end{align*}
where the second equality follows by recalling the penalty representation~\eqref{eq:lp-holding} of the fractional optimum $\LP^*$.

\paragraph{Approach toward deriving~\eqref{eqn:bound_OPT_LSi}.} How can we utilize the fractional openings of item $i$ to account for the minimum cost of ordering this item on dates in $S$? To address this question, consider a service interval $U=[r,t]$ of item $i$ and a period $s\in U$. Suppose that we were to place an order in period $s$ and subsequently postpone it to the first warehouse date on or after $s$. Would this order still meet $U$? The answer is affirmative, as long as there is at least one warehouse date between $s$ and $t$, inclusive. This observation suggests shortening each service interval by moving its right endpoint back to a suitably chosen warehouse date within this interval. Clearly, when $U$ contains no warehouse date, we have no choice but to pay its penalty. Once we have shortened the service intervals in this way, we can allow ourselves to place orders in {all} periods. Indeed, any order meeting a shortened interval can be postponed to a warehouse date while still meeting the original interval. Importantly, since the warehouse date to which we postpone
an order depends only on its original ordering period $s$, the very same postponement works simultaneously for all shortened intervals containing $s$.

Since a single order may meet a large number of shortened intervals, separately accounting for the cost of meeting each of them  could lead us to count the cost of this order many times. We will therefore examine these intervals one at a time, charging each interval only the increase in the optimal cost resulting from its inclusion. In computing this increase, we allow ourselves to reconsider {all} previous ordering decisions.

\paragraph{How do we account for the resulting charges?} By summing these increases, we obtain the minimum combined cost of placing orders and paying penalties for missed shortened intervals. Consequently, letting $I_U$ denote the shortened interval of $U$ and $c_U^i$ denote its charge, our preceding discussion implies that $\OPT_i^{\rm LS}(S)-\sum_{ t\in\D_i } H^i_{t,t} \leq \sum_{U\in\U_i}c_U^i$. Thus, in order to establish~\eqref{eqn:bound_OPT_LSi}, it suffices to account for a $\mu$-fraction of each charge in expectation, utilizing the fractional setup and holding costs of item $i$. To this end, we write
\begin{equation} \label{eqn:charge_decomp}
\mu c_U^i
    ~~=~~ \underbrace{c_U^i y^{i,*}(I_U)}_{\text{Lemma~\ref{lem:greedy-charges}}}
    +\underbrace{c_U^i\cdot\big(\mu-y^{i,*}(I_U)\big)}_{\text{Lemma~\ref{lem:greedy-holding}}} .    
\end{equation}
To account for the first term, let us examine the contribution of a single fractional opening $y_s^{i,*}$. Clearly, upon summing the first term over all service intervals of item $i$, this opening appears once for each shortened interval containing $s$, multiplied by the charge of the corresponding interval. We will show that these charges sum up to at most $K_i$. Thus, the total amount we attribute to $y_s^{i,*}$ is at most $K_i y_s^{i,*}$, precisely what we pay for this opening in~\eqref{eq:lp}. What about the second term? Here, we will show that its expectation is upper-bounded by $\pi_U^i q_U^{i,*}$,
the fractional penalty associated with the {original} interval $U$. It is worth noting that the difference $\mu-y^{i,*}(I_U)$ may well be negative. Indeed, when $y^{i,*}(I_U)>\mu$, the fractional openings in $I_U$ alone suffice to account for the entire scaled charge $\mu c_U^i$. 

\subsection{Shortening service intervals and assigning charges}\label{sec:interval-charges}

\paragraph{Where can we place orders?} Let us fix an item $i\in[n]$ and a realization of the warehouse calendar $S$. For each service interval $U=[r,t]\in\U_i$ with $S\cap U\neq\emptyset$, we pick a date $b_U\in S\cap U$ as explained below and define the {shortened service interval} of $U$ to be $I_U=[r,b_U]$. When $S\cap U=\emptyset$, we set $I_U=\emptyset$. How does the cost of an optimal item calendar change when we replace each service interval $U$ by $I_U$, keeping its original penalty $\pi_U^i$, and allow orders in all periods? The next claim, whose proof is presented in Appendix~\ref{app:proof_clm_modified_LS_short}, shows that these modifications cannot decrease the optimal cost, regardless of our choice of the warehouse dates $b_U$.

\begin{claim}\label{clm:modified_LS_short}
For every item $i\in[n]$, 
\[
    \OPT_i^{\rm LS}(S)
    ~~\leq~~ \sum_{t\in\D_i}H^i_{t,t}
    +\min_{Q\subseteq\T}\left\{
        K_i\cdot |Q|
        +\sum_{\substack{U\in\U_i:\\ Q\cap I_U=\emptyset}}\pi_U^i
    \right\} .
\]
\end{claim}

\paragraph{How much do we charge each interval?} Suppose that we examine the service intervals of item $i$ in some order, $U_1,\ldots,U_N$. For every $k=0,\ldots,N$, let $P_k^i$ be the optimal value of the minimization problem in Claim~\ref{clm:modified_LS_short} when we account only for the first $k$ intervals, namely, 
\[
    P_k^i ~~=~~ \min_{Q\subseteq\T}
    \left\{K_i\cdot |Q|+\sum_{\substack{\kappa \in [k]:\\ Q\cap I_{U_\kappa}=\emptyset}}\pi_{U_\kappa}^i\right\} .
\]
Clearly, $0 = P_0^i \leq P_1^i \leq \cdots \leq P_N^i$. Now, we define the {charge} of $U_k$ to be $c_{U_k}^i = P_k^i-P_{k-1}^i$. It is important to note that the two minima defining $P_{k-1}^i$ and $P_k^i$ may be attained by entirely different sets of ordering periods. Nevertheless, by retaining a minimizer for $P_{k-1}^i$ and paying the new penalty if necessary, we obtain $P_k^i\leq P_{k-1}^i+\pi_{U_k}^i$, and consequently, $0\leq c_{U_k}^i\leq\pi_{U_k}^i$. In particular, when $I_{U_k} = \emptyset$, every choice of $Q$ incurs the new penalty, in which case $c_{U_k}^i=\pi_{U_k}^i$. Given these charges, by observing that $\sum_{k=1}^N c_{U_k}^i=P_N^i-P_0^i=P_N^i$, the upper bound in Claim~\ref{clm:modified_LS_short} on the cost of an optimal calendar for item $i$ can be written as
\begin{equation} \label{eqn:OPT_LSi_charges}
\OPT_i^{\rm LS}(S) ~~\leq~~ \sum_{t\in\D_i}H^i_{t,t}+ P_N^i ~~=~~  \sum_{t\in\D_i}H^i_{t,t}+\sum_{U\in\U_i}c_U^i .    
\end{equation}
It is worth noting that, for any fixed choice of the shortened service intervals, the overall charge $\sum_{U\in\U_i}c_U^i$ is independent of the order in which we examine these intervals, even though individual charges may well depend on this order.

\paragraph{How far can we extend the shortened intervals?} So far, our upper bound~\eqref{eqn:OPT_LSi_charges} holds for any choice of the warehouse dates $b_U$ and for any order of interval examination. In choosing $b_U$, we would like to retain as much of the fractional opening $y^{i,*}(U)$ as possible. From this perspective, the natural choice would be the {last} warehouse date in $U$. However, in the second term of decomposition~\eqref{eqn:charge_decomp}, both the charge $c_U^i$ and the fractional opening $y^{i,*}(I_U)$ depend on the same marks, and we wish to bound the expectation of $c_U^i\cdot(\mu-y^{i,*}(I_U))$ in spite of this dependence. 

To this end, we associate with each interval $U=[r,t]$ an {observation mark} $v_U$. As shown below, by suitably choosing the order in which we examine service intervals, we can determine the charge of $U$ upon observing this mark, while allowing the right endpoint of $I_U$ to depend on the very next mark as well. Where should we start looking for $v_U$? Since the first mark and all subsequent gaps are at most $1$, every segment of the form $(p,p+1]$, with $p\geq 0$, contains at least one mark. Thus, even when $(X_{r-1},X_t]$ is longer than one unit, we can restrict our attention to its last unit while still encountering a mark. Specifically, we set $p_U=\max\{X_{r-1},X_t-1\}$ and $v_U=p_U+D_{p_U}$, meaning that $v_U$ is the first mark strictly to the right of $p_U$. From here, we distinguish between two cases:
\begin{itemize}
    \item \emph{When $v_U>X_t$}, the entire segment $(X_{r-1},X_t]$ contains no mark and we have $I_U=\emptyset$. In this case, by the preceding discussion, our segment is necessarily shorter than one unit, implying that $p_U=X_{r-1}$.

    \item \emph{When $v_U\leq X_t$}, the observation mark $v_U$ itself provides us with a warehouse date in $U$. Can we extend our shortened interval any further? To this end, suppose that $v_U=M_j$, meaning that the very next mark along the warehouse line is $M_{j+1}$. If $M_{j+1}\leq X_t$, we let $\bar v_U=M_{j+1}$; otherwise, $\bar v_U=M_j$. In either case, $b_U$ is  chosen as the warehouse date corresponding to $\bar v_U$. Recalling that $\tau(m)$ denotes the unique period $s$ for which $m\in(X_{s-1},X_s]$, we set $b_U=\tau(\bar v_U)$ and $I_U=[r,b_U]$.
\end{itemize}

We examine the intervals $U=[r,t]\in\U_i$ in nondecreasing order of $v_U$, breaking ties by increasing $t$ and then by increasing $r$. Why do we look at most one mark beyond the observation mark $v_U$, even when further marks occur by $X_t$? In this way, by the time $v_U$ is observed, we have already determined the right endpoints of all nonempty shortened intervals with {earlier} observation marks. Indeed, even the mark immediately following any earlier observation mark occurs no later than $v_U$. What about intervals having the very same observation mark as $U$? Interestingly, even though the right endpoints of their shortened intervals may still depend on the location of the next mark, we can already determine the charge of $U$. This property, formally stated in the next claim and proved in Appendix~\ref{app:proof-charge-observation}, will play a crucial role in accounting for the fractional
holding costs of item $i$.

\begin{claim} \label{clm:charge-observation}
For every service interval $U\in\U_i$, the charge $c_U^i$ is determined by the marks up to and including $v_U$.
\end{claim}

\paragraph{Accounting for item opening and holding costs.} The next lemma, whose proof is presented in Section~\ref{sec:sharing}, shows that for every period $s$, the charges of all shortened intervals containing $s$ sum up to at most the cost $K_i$ of a single order of item $i$. Interestingly, this bound holds for every realization of the marks.

\begin{lemma} \label{lem:greedy-charges}
For every period $s\in\T$, we have
$\sum_{U\in\U_i: s\in I_U}c_U^i\leq K_i$.
\end{lemma}

As we show below, this bound allows us to account for the first term in decomposition~\eqref{eqn:charge_decomp} by utilizing the fractional setup cost of item $i$. What about the second term? The next lemma, whose proof is provided in Section~\ref{sec:projection}, shows that for every service interval $U\in\U_i$, the expected value of this term is upper-bounded by the fractional penalty associated with the original interval $U$.

\begin{lemma}\label{lem:greedy-holding}
For every service interval $U\in\U_i$, we have $\expar{c_U^i\cdot(\mu-y^{i,*}(I_U))} \leq \pi_U^i q_U^{i,*}$.
\end{lemma}

\paragraph{Establishing inequality~\eqref{eqn:bound_OPT_LSi}.} We are now ready to derive the desired bound on the expected cost $\expar{\OPT_i^{\rm LS}(S)}$ of an optimal calendar for item $i$, as stated in inequality~\eqref{eqn:bound_OPT_LSi}. For this purpose, by taking expectations in our upper bound~\eqref{eqn:OPT_LSi_charges}, we conclude that
\begin{align}
    \ex{\OPT_i^{\rm LS}(S)} - \sum_{t\in\D_i}H^i_{t,t}
    &~~\leq~~ \sum_{U\in\U_i}\ex{c_U^i} \nonumber \\
    &~~=~~ \frac{1}{\mu}\cdot\sum_{U\in\U_i}
    \ex{c_U^i y^{i,*}(I_U)+c_U^i\cdot\left(\mu-y^{i,*}(I_U)\right)} \nonumber\\
    &~~\leq~~ \frac{1}{\mu}\cdot\left(
    \ex{\sum_{U\in\U_i}c_U^i y^{i,*}(I_U)}
    +\sum_{U\in\U_i}\pi_U^i q_U^{i,*}\right) \label{eqn:derive_bound_OPT_LSi_1}\\
    &~~=~~ \frac{1}{\mu}\cdot\left(
    \ex{\sum_{s\in\T}y_s^{i,*}\cdot
    \sum_{U\in\U_i: s\in I_U}c_U^i}
    +\sum_{U\in\U_i}\pi_U^i q_U^{i,*}\right) \nonumber \\
    &~~\leq~~ \frac{1}{\mu}\cdot\left(
    K_i y^{i,*}(\T)+\sum_{U\in\U_i}\pi_U^i q_U^{i,*}\right) . \label{eqn:derive_bound_OPT_LSi_2}
\end{align}
Here, inequality~\eqref{eqn:derive_bound_OPT_LSi_1} is obtained by separately  applying Lemma~\ref{lem:greedy-holding} to each service interval $U\in\U_i$. Inequality~\eqref{eqn:derive_bound_OPT_LSi_2} follows by recalling that, according to Lemma~\ref{lem:greedy-charges}, for every realization of the marks, the charges of all shortened intervals containing any given period $s$ sum up to at most $K_i$.

\subsection{Proof of Lemma~\ref{lem:greedy-charges}}\label{sec:sharing}

Let us fix a realization $M_1 < M_2 < \cdots$ of the marks and a period $s\in\T$. To better understand the difficulty in proving $\sum_{U\in\U_i: s\in I_U}c_U^i\leq K_i$, suppose for a moment that all shortened intervals containing $s$ appear consecutively in our order of examination. In this case, the sum of their charges is precisely the increase in optimal cost due to examining these intervals. Clearly, this increase is at most $K_i$, since we can retain an optimal set of orders for all preceding intervals and simply add an order in period $s$. However, in general, two such intervals could be separated by a shortened interval that does not contain $s$. By simply adding an order in period $s$, we may have to pay the entire penalty of the intervening interval. Interestingly, as we show below, if the intervening interval is charged less than its penalty, all subsequent shortened intervals containing $s$ have zero charge.

\paragraph{Auxiliary claim 1: Order of right endpoints.} Recall that we examine the service intervals in nondecreasing order of their observation marks, breaking ties by increasing $t$ and then by increasing $r$. We claim that, in this order, the right endpoints of the nonempty shortened intervals are nondecreasing as well. To see why, consider two service intervals $U=[r,t]$ and $V=[r',t']$, where $U$ precedes $V$ and both $I_U$ and $I_V$ are nonempty. We distinguish between two cases, depending on the relation between $v_U$ and $v_V$.
\begin{itemize}
    \item \emph{When $v_U<v_V$}, even the mark immediately following $v_U$ occurs no later than $v_V$. Since $\bar v_U$ is either $v_U$ itself or the mark immediately following it, we have $\bar v_U\leq v_V\leq\bar v_V$.

    \item \emph{When $v_U=v_V$}, by our rule for breaking ties, we have $t\leq t'$, implying that $X_t\leq X_{t'}$. Consequently, if we utilize the mark immediately following our common observation mark for $U$, we necessarily utilize it for $V$ as well, in which case $\bar v_U=\bar v_V$.     Otherwise, $\bar v_U=v_U=v_V\leq\bar v_V$.
\end{itemize}
Since $\tau$ is nondecreasing along the warehouse line, in either case, we have $b_U=\tau(\bar v_U)\leq\tau(\bar v_V)=b_V$.

\paragraph{Auxiliary claim 2: Charges of nested intervals.} Suppose that $I_{U_j}\subseteq I_{U_k}$ for some $j<k$. If we charge $U_j$ less than its penalty (i.e., $c_{U_j}^i < \pi_{U_j}^i$), every minimizer for $P_j^i$ must meet $I_{U_j}$ and, in particular, must meet $I_{U_k}$ as well. Indeed, any set of orders missing $I_{U_j}$ incurs a cost of at least $P_{j-1}^i+\pi_{U_j}^i > P_{j-1}^i+ c_{U_j}^i = P_j^i$ for the first \(j\) intervals. However, in accounting for the intervals examined between $U_j$ and $U_k$, we may well reconsider all of our previous ordering decisions. Can we still meet $I_{U_k}$ at no additional cost, thereby ensuring that $P_k^i=P_{k-1}^i$? By making use of the previously established ordering of right endpoints, we answer this question in the affirmative. The proof of the next claim is presented in Appendix~\ref{app:proof-nested-charges}.

\begin{claim}\label{clm:nested-charges}
Suppose that $I_{U_j}\subseteq I_{U_k}$ for some $1\leq j<k\leq N$. If $c_{U_j}^i<\pi_{U_j}^i$, then $c_{U_k}^i=0$.
\end{claim}

\paragraph{Sharing the cost of an order.} Let $k^-$ and $k^+$ respectively be the first and last indices for which the shortened interval contains $s$ and the corresponding charge is positive. We assume that there is such an index, since otherwise the desired bound $\sum_{U\in\U_i: s\in I_U}c_U^i\leq K_i$ trivially holds. Consider any $k^- <\kappa< k^+$ for which $s\notin I_{U_\kappa}$. When $I_{U_\kappa}$ is nonempty, its right endpoint $b_{U_\kappa}$ satisfies $s \leq b_{U_{k^-}} \leq b_{U_\kappa} \leq b_{U_{k^+}}$, where the first inequality follows from our choice of $k^-$, whereas the remaining two inequalities follow from auxiliary claim~1. Since $I_{U_\kappa}$ does not contain $s$, it must lie entirely to the right of $s$, implying that $I_{U_\kappa}\subseteq [s,b_{U_{k^+}}]\subseteq I_{U_{k^+}}$. The same inclusion obviously holds when $I_{U_\kappa}=\emptyset$. Now, had we charged $U_\kappa$ less than its penalty, Claim~\ref{clm:nested-charges} would imply that $c_{U_{k^+}}^i=0$, contradicting our choice of $k^+$. Consequently, recalling that $c_{U_\kappa}^i\leq\pi_{U_\kappa}^i$, we must have $c_{U_\kappa}^i=\pi_{U_\kappa}^i$.

We are now ready to make use of the argument outlined at the beginning of this proof. Specifically, by the definition of our charges,
\[
    \sum_{\kappa=k^-}^{k^+} c_{U_\kappa}^i
    ~~=~~ P_{k^+}^i-P_{k^- -1}^i
    ~~\leq~~ K_i+\sum_{\substack{k^-\leq\kappa\leq k^+:\\ s\notin I_{U_\kappa}}}\pi_{U_\kappa}^i
    ~~=~~ K_i+\sum_{\substack{k^-\leq\kappa\leq k^+:\\ s\notin I_{U_\kappa}}}c_{U_\kappa}^i .
\]
To obtain the inequality above, let us retain a minimizer for $P_{k^- -1}^i$ and add an order in period $s$, at an additional cost of at most $K_i$. In this way, when accounting for $U_{k^-},\ldots,U_{k^+}$, the only additional penalties we may incur are those of shortened intervals not containing $s$. The last equality follows from our preceding observation that each such interval is charged its entire penalty. Consequently, by rearranging this inequality and recalling our choice of $k^-$ and $k^+$, we obtain
\[
    \sum_{U\in\U_i:\,s\in I_U}c_U^i
    ~~=~~ \sum_{\substack{k^-\leq\kappa\leq k^+:\\ s\in I_{U_\kappa}}}c_{U_\kappa}^i
    ~~\leq~~ K_i .
\]

\subsection{Proof of Lemma~\ref{lem:greedy-holding}}\label{sec:projection}

Let us fix a service interval $U=[r,t]\in\U_i$ and denote by $q=q_U^{i,*}$ the fraction of demand $(i,t)$ supplied prior to period $r$ by our fractional solution. To show that $\expar{c_U^i\cdot(\mu-y^{i,*}(I_U))} \leq \pi_U^i q$, letting $Z_U^i = \pi_U^i q-c_U^i\cdot(\mu-y^{i,*}(I_U))$, we will argue that $\expar{Z_U^i}\geq 0$.

Clearly, when $q\geq\mu$, we have $Z_U^i\geq 0$ for every realization of the marks, since $y^{i,*}(I_U)\geq 0$ and $0\leq c_U^i\leq\pi_U^i$. Suppose, therefore, that $q<\mu$. When $U$ contains no warehouse date, $I_U=\emptyset$ and we are charged the entire penalty $\pi_U^i$, implying that
\[
    Z_U^i ~~=~~ \pi_U^i q-\pi_U^i\mu
    ~~=~~ -\pi_U^i\cdot(\mu-q) ~~\leq~~ 0 .
\]
Why do we make up for this loss when $U$ does contain a warehouse date? To answer this question, we first derive a lower bound on the expected value of $Z_U^i$ given the marks up to and including $v_U$. We then show that, upon averaging over these marks, the resulting savings suffice to offset the preceding loss, thereby establishing that $\expar{Z_U^i}\geq 0$.

\paragraph{What do we know upon observing $v_U$?} Recall that $v_U$ is the first mark strictly to the right of $p_U=\max\{X_{r-1},X_t-1\}$. Starting at $p_U$, we have a distance of $\ell_U=X_t-p_U$ available to us before reaching $X_t$, whereas the distance to the first mark is $D_{p_U}=v_U-p_U$. In particular, $U$ contains a warehouse date precisely when $D_{p_U}\leq\ell_U$. Here, both $p_U$ and $\ell_U$ are fixed by our fractional solution. Since $X_t-X_{r-1}\geq y^{i,*}(U)\geq 1-q$, we have $\ell_U=\min\{1,X_t-X_{r-1}\}\geq 1-q$. On the other hand, $D_{p_U}$ is a random variable, distributed identically to $D_0$ by Lemma~\ref{lem:fixed-wait}.

Let $\mathcal F$ denote the information provided by the marks observed up to and including $v_U$. At this point, we know $D_{p_U}$ and, by Claim~\ref{clm:charge-observation}, we also know $c_U^i$. What about the remaining quantities in the definition of $Z_U^i$? Clearly, $\pi_U^i$, $q$, and $\mu$ are all deterministic. However, even though the fractional openings of item $i$ are fixed as well, we may have yet to determine which of these openings are included in $y^{i,*}(I_U)$. Indeed, when $v_U=M_j\leq X_t$, the right endpoint of $I_U$ is $\tau(M_{j+1})$ if $M_{j+1}\leq X_t$, and $\tau(M_j)$ otherwise. Consequently, by taking conditional expectations and rearranging terms, 
\begin{equation} \label{eqn:rep_Ez_F}
\ex{\left. Z_U^i \right|\mathcal F}
    ~~=~~ (\pi_U^i-c_U^i)\cdot q
    +c_U^i\cdot\left(
    \ex{\left.y^{i,*}(I_U)\right|\mathcal F}
    -(\mu-q)\right) .    
\end{equation}
Since $0\leq c_U^i\leq\pi_U^i$, we have
$\expar{Z_U^i|\mathcal F}\geq 0$ as soon as
$\expar{y^{i,*}(I_U)|\mathcal F}\geq\mu-q$.

\paragraph{How much of the fractional opening do we retain?} The next claim   shows that we can indeed guarantee this lower bound whenever $D_{ p_U }\leq \ell_U$. Moreover, we actually gain an important improvement when $X_t-(1-\mu)<v_U\leq X_t$. 

\begin{claim} \label{clm:retained-opening}
On the event $D_{ p_U }\leq \ell_U$, we have $\expar{y^{i,*}(I_U) | \mathcal F}
\geq \mu-q+[D_{ p_U }+1 - \mu -\ell_U]^+$.
\end{claim}
\begin{proof}
Suppose that $D_{ p_U }\leq \ell_U$ and let $d=X_t-v_U=\ell_U-D_{ p_U }$ be the distance remaining from $v_U$ to $X_t$. Recall that in determining the right endpoint of $I_U$, when $v_U=M_j$, we utilize the next mark $M_{j+1}$ as well, provided that it occurs by $X_t$. Thus, the mark $\bar v_U$ is either $M_j$ or $M_{j+1}$. How far is $\bar v_U$ from $X_t$ in expectation? For every $j\geq 1$, whether $v_U=M_j$ is determined by $M_1,\ldots,M_j$, whereas the subsequent gap $\Delta_j$ is independent of all these marks. Consequently, conditional on $\mathcal F$, the gap following $v_U$ still has the distribution of $\Delta$. If this gap is of length $x\leq d$, we advance by $x$ along the warehouse line. Otherwise, we remain at $v_U$. Recalling that $\Delta$ has density $f_{ \Delta }(x) = \frac{ 1 }{ x }$ over $[\frac{ 1 }{ e },1]$ and that $0\leq d\leq 1$, we obtain
\[
    \ex{X_t-\bar v_U|\mathcal F}
    ~~=~~ d-\int_{1/e}^1 x\cdot\ind\{x\leq d\}\cdot\frac{1}{x} dx
    ~~=~~ d- \left[ d-\frac{ 1 }{ e } \right]^+ ~~=~~ \min \left\{ d,\frac{1}{e} \right\} .
\]

How does this distance relate to the fractional opening we retain? Since $I_U=[r,\tau(\bar v_U)]$, we lose only the fractional openings in periods $\tau(\bar v_U)+1,\ldots,t$. Thus,
\begin{equation} \label{eq:opening-tail}
y^{i,*}(I_U) ~~=~~ y^{i,*}(U)-\sum_{s=\tau(\bar v_U)+1}^t y_s^{i,*}  ~~\geq~~ 1-q-(X_t-X_{\tau(\bar v_U)})  ~~\geq~~ 1-q-(X_t-\bar v_U) . 
\end{equation}
Here, the first inequality follows from $y^{i,*}(U)\geq 1-q$ and $y_s^{i,*}\leq x_s^*$ for every period $s$. The second holds since the mark $\bar v_U$ occurs no later than the right endpoint $X_{\tau(\bar v_U)}$ of its segment. Taking conditional expectations in~\eqref{eq:opening-tail} and recalling that $\mu=1-\frac{1}{e}$ and $d=\ell_U-D_{p_U}$, we conclude that
\begin{align*}
    \ex{\left. y^{i,*}(I_U) \right| \mathcal F}
    &~~\geq~~ 1-q-\ex{X_t-\bar v_U|\mathcal F}\\
    &~~=~~ 1-q-\min\left\{d,\frac{1}{e}\right\}\\
    &~~=~~ 1-q-\frac{1}{e}
    +\left[\frac{1}{e}-d\right]^+\\
    &~~=~~ \mu-q+[D_{p_U}+1-\mu-\ell_U]^+ .
    \qedhere
\end{align*}
\end{proof}

\paragraph{How much do we save when $U$ contains a warehouse date?} Returning to our expression~\eqref{eqn:rep_Ez_F} for $\expar{Z_U^i | \mathcal F}$ and applying Claim~\ref{clm:retained-opening}, on the event $D_{ p_U }\leq \ell_U$ we obtain
\begin{equation}\label{eq:greedy-gain}
\ex{\left. Z_U^i \right|\mathcal F} ~~\geq~~ (\pi_U^i-c_U^i)\cdot q+c_U^i\cdot[D_{ p_U }+1-\mu-\ell_U ]^+ ~~\geq~~ \pi_U^i\cdot\min\{q, [D_{ p_U }+1-\mu-\ell_U ]^+\} .
\end{equation}
Here, the coefficients $\pi_U^i-c_U^i$ and $c_U^i$ are both nonnegative and sum up to $\pi_U^i$. Thus, the second inequality follows by replacing $q$ and $[D_{ p_U }+1-\mu-\ell_U ]^+$ by the smaller of the two.

\paragraph{Do these savings suffice?} For every $0\leq q\leq\mu$ and $x,\ell\geq 0$, let $g_q(x,\ell)=\min\{q,[x+1-\mu-\ell]^+\}$. In order to determine whether the expected savings derived in inequality~\eqref{eq:greedy-gain} suffice to compensate for the loss incurred when $U$ contains no warehouse date, we observe that
\begin{align}
    \ex{Z_U^i}
    &~~=~~ \ex{\expar{Z_U^i|\mathcal F}} \nonumber \\
    &~~=~~ \ex{\expar{Z_U^i|\mathcal F}
    \cdot\ind\{D_{p_U}\leq\ell_U\}}
    +\ex{\expar{Z_U^i|\mathcal F}
    \cdot\ind\{D_{p_U}>\ell_U\}} \nonumber \\
    &~~\geq~~ \ex{\pi_U^i\cdot g_q(D_{p_U},\ell_U)
    \cdot\ind\{D_{p_U}\leq\ell_U\}}
    -\ex{\pi_U^i\cdot(\mu-q)
    \cdot\ind\{D_{p_U}>\ell_U\}} \label{eqn:savings_suffice_1}\\
    &~~=~~ \pi_U^i\cdot\left(
    \ex{g_q(D_{p_U},\ell_U)\cdot\ind\{D_{p_U}\leq\ell_U\}}
    -(\mu-q)\cdot\pr{D_{p_U}>\ell_U}\right) \nonumber \\
    &~~=~~ \pi_U^i\cdot\left(
    \ex{g_q(D_0,\ell_U)\cdot\ind\{D_0\leq\ell_U\}}
    -(\mu-q)\cdot\pr{D_0>\ell_U}\right) . \label{eqn:savings_suffice_2}
\end{align}
Here, to derive inequality~\eqref{eqn:savings_suffice_1}, we observe that on the event $D_{ p_U }\leq \ell_U$, we have $\expar{Z_U^i|\mathcal F}\geq\pi_U^i\cdot g_q(D_{p_U},\ell_U)$ by~\eqref{eq:greedy-gain}. On the complementary event $D_{ p_U }> \ell_U$, we already know that $I_U=\emptyset$ and $c_U^i=\pi_U^i$, implying that $\expar{Z_U^i|\mathcal F}=-\pi_U^i\cdot(\mu-q)$. Equality~\eqref{eqn:savings_suffice_2} holds since $D_{p_U}$ is distributed identically to $D_0$, by Lemma~\ref{lem:fixed-wait}. Consequently, in order to establish that $\expar{Z_U^i} \geq 0$, it suffices to show that the first term within the parentheses in~\eqref{eqn:savings_suffice_2} is at least as large as the second. The next claim, whose proof is presented in Appendix~\ref{app:proof-mark-savings}, provides precisely the comparison we need.

\begin{claim}\label{clm:mark-savings}
For every $0\leq q\leq\mu$ and $1-q\leq\ell\leq 1$, we have $\expar{g_q(D_0,\ell)\cdot\ind\{D_0\leq\ell\}} \geq (\mu-q)\cdot\prpar{D_0>\ell}$.
\end{claim}

%% file: TEX-Integrality-Gap-Path-Sampling.tex
\section{Integrality Gap} \label{sec:integrality_gap}

In what follows, we establish Theorem~\ref{thm:integrality_gap} by showing that, for every integer \(D\ge 2\), there exists a JRPD instance \(I_D\) for which $\LP(I_D) \leq \frac{5D^2}{4(D-1)}$ and $\OPT(I_D) \geq \frac{7D}{4}-\frac{1}{2}$. Consequently, the integrality gap of~\eqref{eq:lp} is at least $\liminf_{D \to \infty} \frac{ \OPT(I_{D}) }{ \LP(I_{D}) } \geq \frac{ 7 }{ 5 }$. Section~\ref{subsec:gap_instance} introduces this family of instances and states the ordering lemma that guides our choice of demand windows. In Section~\ref{subsec:gap_lp}, we show how to cover these windows by a low-cost fractional schedule. Section~\ref{subsec:gap_opt} explains why our window structure forces additional item orders in every integral schedule. Finally, Section~\ref{subsec:lem_ordering} proves the ordering lemma by sampling lists from a tree of nested intervals.

\subsection{Instance construction} \label{subsec:gap_instance}

Given an integer \(D\ge2\), we will construct an instance $I_D$ whose planning horizon is divided into $M \geq D$ months, numbered \(1,\ldots,M\), each consisting of $D$ days. Every month-day pair $(m,d)$ is called a date, and we assume that these dates are linearly arranged, first by month and then by day, namely, $(1,1), (1,2), \ldots , (M,D-1), (M,D)$.

\paragraph{The ordering lemma.} As explained below, each item will be associated with an increasing list \(L=(\ell_1,\ldots,\ell_k)\) of months, whose length $k$ may vary from one item to another. To better understand the guiding principle behind creating these lists, suppose that the function \(\Psi:[M]\to[D]\) marks a single day \(\Psi(m)\) in each month \(m\). While the sequence of dates $(\ell_1,\Psi(\ell_1)),\ldots,(\ell_k,\Psi(\ell_k))$ is increasing, the day numbers $\Psi(\ell_1),\ldots,\Psi(\ell_k)$ themselves can rise, fall, or remain unchanged. Here, a weak rise is an index \(1\leq j \leq k-1\) for which \(\Psi(\ell_j)\leq\Psi(\ell_{j+1})\), and we denote the number of such rises by \(R_\Psi(L)\). For example, the sequence of marked days \((3,1,1,4)\) has two weak rises, one from \(1\) to \(1\) and another from \(1\) to \(4\).

The next lemma provides the special structure required for our construction: A distribution over increasing lists of length $D$, in which each month appears with probability $\frac{ D }{ M }$, while ensuring $\frac{ D }{ 2 } - O(1)$ weak rises in expectation for any function \(\Psi:[M]\to[D]\). The proof of this result, whose specifics are presented in Section~\ref{subsec:lem_ordering}, is similar in spirit to the ordered tree sampling method of \cite{GuruswamiHMRC11} and \cite{ChatziafratisM23}.

\begin{lemma} \label{lem:ordering}
For any integer \(D\ge 2\), there exist an integer \(M\ge D\) and a probability distribution \(\mu\) on the set $\mathcal L_{M,D} =\{(\ell_1,\ldots,\ell_D)\in[M]^D : \ell_1<\cdots<\ell_D\}$ satisfying the following properties:
\begin{enumerate}
    \item \(\mu(\{L\})\) is rational for every \(L\in\mathcal L_{M,D}\).

    \item $\prsubpar{L \sim \mu}{m\in L}=\frac{D}{M}$, for every month \(m\in[M]\).

    \item $\exsubpar{L \sim \mu}{R_\Psi(L)}\ge \frac{D-1}{2}$, for every function \(\Psi:[M]\to[D]\).
\end{enumerate}
\end{lemma}

\paragraph{The path-sampling distribution $\hat{\mu}$.} We first fix the number of months $M$ and the distribution $\mu$ over increasing lists according to Lemma~\ref{lem:ordering}. By property~1, there exists a positive integer $N$ for which $N \cdot \mu(\{L\})$ is an integer for every list $L \in \mathcal L_{M,D}$. We proceed by constructing a directed acyclic multigraph on the set of nodes $\{0,1,\ldots,M+1\}$. Specifically, for each list $L=(\ell_1,\ldots,\ell_D) \in \mathcal L_{M,D}$, we add $N \cdot \mu(\{L\})$ copies of the directed path $0 \to \ell_1 \to \cdots \to \ell_D \to M+1$, retaining all parallel arcs. Finally, we employ a well-known procedure for sampling a random path according to an acyclic unit flow (see, e.g., \citet[Sec.~3.6.2]{Raghavan86} and \citet[Prop.~3.2]{LyonsP16}). Starting at node $0$, at each step, one of the outgoing arcs of the current node is chosen uniformly at random, independently of how this node was reached, up until arriving at node $M+1$. The intermediate nodes of this path form an increasing list $L$, whose distribution will be denoted by $\hat{\mu}$.

In this sampling procedure, each arc is traversed with probability $\frac{1}{N}$. Indeed, this claim holds for all arcs leaving $0$. Proceeding by induction on $m$, suppose that node $m$ has $r$ incoming arcs. Since we traverse at most one of these arcs, by the induction hypothesis, we reach $m$ with probability $\frac{r}{N}$. Now, each original path entering $m$ also leaves it, meaning that this probability is equally split among $r$ outgoing arcs, each taking a share of $\frac{1}{N}$. Thus, the probability of each month appearing on the sampled list, as well as that of each pair of months appearing consecutively, remains unchanged when moving from $\mu$ to $\hat\mu$. In particular, by Lemma~\ref{lem:ordering}(2), we have $\prsubpar{L\sim\hat\mu}{m\in L}=\frac{D}{M}$ for every month $m\in[M]$, implying in turn that $\exsubpar{L\sim\hat\mu}{|L|} =\sum_{m\in[M]}\prsubpar{L\sim\hat\mu}{m\in L}=D$. Moreover, since each weak rise is determined by a single arc, for every marking $\Psi:[M]\to[D]$, Lemma~\ref{lem:ordering}(3) implies that $\exsubpar{L\sim\hat\mu}{R_\Psi(L)} =\exsubpar{L\sim\mu}{R_\Psi(L)}\geq\frac{D-1}{2}$.

\paragraph{Instance description.} Next, we create the underlying collection of items, demand windows, and ordering costs as follows:
\begin{itemize}
    \item \textit{Items and costs.} Let $\mathcal L=\{L:\hat\mu(\{L\})>0\}$ be the set of lists having positive probability under $\hat \mu$. For every list $L\in{\cal L}$, we create a corresponding item, also denoted by $L$, with an individual ordering cost of $K_L=\hat\mu(\{L\})$. Our joint ordering cost     is set to $K_0=\frac{D}{4M}$.    

    \item \textit{Item windows.} For each item $L$, we write down the $D\cdot|L|$ dates of its $|L|$ months in chronological order (henceforth, listed dates). Each block of $D-1$ consecutive entries in this list defines a demand window extending from its first date to its last, inclusive. Such a window may contain dates of unlisted months as well. Consequently, in any feasible schedule, item $L$ must be ordered at least once in every calendar interval containing at least $D-1$ of its listed dates.
\end{itemize}

\subsection{Upper bound on \texorpdfstring{$\LP(I_{D})$}{}} \label{subsec:gap_lp}

To bound the fractional optimum, we spread joint orders evenly over all dates and each item orders evenly over its listed dates. To better understand what order fraction suffices for this purpose, consider an arbitrary item $L \in {\cal L}$. While the demand windows of this item may considerably  vary in length, each contains precisely $D-1$ of its listed dates. Therefore, as argued below, an order fraction of $\frac{1}{D-1}$ on each of these dates suffices to cover all demand windows.

\begin{lemma}\label{lem:fractional}
$\LP(I_D)\leq\frac{5D^2}{4(D-1)}$.
\end{lemma}
\begin{proof}
To derive the desired claim, we construct a feasible fractional solution $(x,y)$ with an objective value of precisely $\frac{5D^2}{4(D-1)}$. For this purpose, we set the joint ordering variable of every date to $x_{(m,d)}=\frac{1}{D-1}$. Similarly, every item $L$ sets an ordering quantity of $y^L_{(m,d)}=\frac{1}{D-1}$ on each of its listed dates, and zero on any other date. To verify feasibility, note that this choice clearly satisfies $0\leq y^L_{(m,d)}\leq x_{(m,d)}\leq 1$. In addition, consider an arbitrary demand window ${\cal W}$ of item $L$. By construction, this window contains exactly $D-1$ listed dates of item $L$, potentially along with any number of dates belonging to unlisted months. Since the latter dates have zero opening for this item, $\sum_{(m,d)\in{\cal W}} y^L_{(m,d)} = (D-1)\cdot\frac{1}{D-1}=1$, implying that the demand in question is fully covered.

To evaluate the total cost of this solution, we observe that each item $L$ has exactly $D\cdot|L|$ listed dates, implying that its overall ordering quantity is $\frac{D\cdot|L|}{D-1}$. Hence, by our choice of ordering costs,
\begin{align*}
K_0 \cdot \sum_{(m,d)\in{\cal T}} x_{(m,d)}
+ \sum_{L\in{\cal L}} K_L \cdot
  \sum_{(m,d)\in{\cal T}} y^L_{(m,d)}
~~&=~~ \frac{D}{4M}\cdot\frac{MD}{D-1}
+ \sum_{L\in{\cal L}} \hat\mu(\{L\})\cdot
  \frac{D\cdot|L|}{D-1} \\
&=~~ \frac{D^2}{4(D-1)}
+ \frac{D}{D-1}\cdot\exsub{L\sim\hat\mu}{|L|} \\
&=~~ \frac{5D^2}{4(D-1)},
\end{align*}
where the last equality follows since $\exsubpar{L\sim\hat\mu}{|L|}=D$, as shown in Section~\ref{subsec:gap_instance}.
\end{proof}

\subsection{Lower bound on \texorpdfstring{$\OPT(I_{D})$}{}} \label{subsec:gap_opt}

\paragraph{Part 1: Extra item orders.} Now, let us consider an arbitrary feasible integral schedule, with joint orders $S$ and item orders $\{ A_L \}_{L \in {\cal L}}$. By our choice of demand windows, each item $L$ must be ordered at least once in each of its $|L|$ months, since every such month contains $D$ listed dates of this item. To account for the additional item orders over and above these $|L|$ orders, let $B_m = \{ d \in [D] : (m,d) \in S \}$ be the set of joint ordering days in month $m$. We observe that $B_m$ cannot be empty. Indeed, as shown in Section~\ref{subsec:gap_instance}, we have $\prsubpar{L \sim \hat\mu}{m \in L} = \frac{D}{M}$, meaning that there is at least one list $L \in \mathcal L$ in which month $m$ appears. Hence, item $L$ must be ordered at least once in month $m$, leading to at least one joint order in this month.

For every item $L \in \mathcal L$, let $R_B(L)$ be the minimum number of weak rises that can be attained by marking a single day out of $B_m$ in each month $m \in L$, namely,
\[ R_B(L) ~~=~~
\begin{aligned}[t]
\min \quad & R_\Psi(L) \\
\text{s.t.} \quad & \Psi(m) \in B_m \qquad \forall \, m \in L \\
                  & \Psi : [M] \to [D]
\end{aligned} \]
It is worth pointing out that this choice is made separately for each item and, in particular, two items having a common month may mark different days in this month. Moreover, we are free to mark any joint order, even one in which item $L$ does not participate. To better understand how $R_B(L)$ comes into play, suppose one order of item $L$ is marked in each of its listed months. As shown below, each weak rise in the resulting sequence of marked days forces an additional order of this item strictly between the two corresponding marks.

\begin{lemma} \label{lem:gap_extra_orders}
$|A_L| \geq |L| + R_B(L)$, for every item $L \in {\cal L}$.
\end{lemma}
\begin{proof}
Focusing on a single item $L = (\ell_1,\ldots,\ell_k)$, let us choose a marking $\Psi:[M]\to[D]$ for which $(m,\Psi(m))\in A_L$ in every month $m \in L$. Such a choice is clearly possible, since item $L$ must be ordered at least once in each of its listed months, and we can mark an arbitrary day in each of the  remaining months. Moreover, since $A_L \subseteq S$, we have $\Psi(m) \in B_m$ for every month $m \in L$, implying that $\Psi$ is a feasible solution to the optimization problem defining $R_B(L)$. 

Now, suppose that $\ell_j$ and $\ell_{j+1}$ are two consecutive months on this list for which $\Psi(\ell_j) \leq \Psi(\ell_{j+1})$. The open interval between these marked orders contains $D-\Psi(\ell_j)$ listed dates of month $\ell_j$ and $\Psi(\ell_{j+1})-1$ listed dates of month $\ell_{j+1}$, for a total of
$(D-\Psi(\ell_j))+(\Psi(\ell_{j+1})-1) \geq D-1$ listed dates. Consequently, by our choice of demand windows, item $L$ must be ordered at least once strictly between these two marks. Since the open intervals between successive marked orders are pairwise disjoint, different weak rises account for distinct orders over and above the $|L|$ marked ones. We therefore conclude that $|A_L| \geq |L| + R_\Psi(L) \geq |L| + R_B(L)$.
\end{proof}

\paragraph{Part 2: A common marking.} We now turn our attention to bounding the overall cost of the additional item orders accounted for in Lemma~\ref{lem:gap_extra_orders}. To this end, by marking precisely one order for each item $L \in {\cal L}$ in each of its listed months, $|A_L|-|L|$ additional orders are left, implying that the overall cost in question is
\[ \sum_{L \in {\cal L}} K_L \cdot (|A_L|-|L|) ~~\geq~~ \sum_{L \in {\cal L}} K_L \cdot R_B(L) ~~=~~ \sum_{L \in {\cal L}} \hat\mu(\{L\}) \cdot R_B(L) ~~=~~ \exsub{L \sim \hat\mu}{R_B(L)} . \]
Here, the inequality follows from Lemma~\ref{lem:gap_extra_orders}, whereas the first equality holds since $K_L = \hat\mu(\{L\})$ for every item $L$. To lower-bound the resulting  expectation, $\exsubpar{L \sim \hat\mu}{R_B(L)}$, we would like to make use of the discussion in Section~\ref{subsec:gap_instance},
showing that $\exsubpar{L \sim \hat\mu}{R_\Psi(L)} \geq \frac{D-1}{2}$ for every marking $\Psi:[M]\to[D]$. However, in computing $R_B(L)$, we have allowed each item to separately choose its marked days. Interestingly, the next lemma shows that we can choose a common marking $\Psi$ for all items, using only joint ordering days of our schedule, such that the resulting increase in the expected number of weak rises is at most $K_0 \cdot (|S|-M)$, namely, the total cost of all unmarked joint orders.

\begin{lemma} \label{lem:gap_deletion}
There exists a marking $\Psi : [M] \to [D]$ with $\Psi(m) \in B_m$ for every month $m \in [M]$, such that $\exsubpar{L \sim \hat\mu}{R_B(L)} \geq \exsubpar{L \sim \hat\mu}{R_\Psi(L)} - K_0 \cdot (|S|-M)$.
\end{lemma}
\begin{proof}
To construct the desired marking, we initially set $C_m=B_m$ for every month $m \in [M]$. In what follows, we gradually eliminate days from consideration, with $C_m$ keeping track of those days that are still available for marking in month $m$. For any such collection $C=(C_1,\ldots,C_M)$, we define $R_C(L)$ in exactly the same way as $R_B(L)$, with each set $B_m$ replaced by $C_m$. 

To explain how days are eliminated, suppose that $m$ is a month for which $|C_m| \geq 2$. We observe that removing a day from $C_m$ can increase $R_C(L)$ only for items $L$ having month $m$ on their list, since otherwise $C_m$ does not appear in the optimization problem defining $R_C(L)$. Consequently, we first consider the increase in the expected number of weak rises conditional on $m \in L$, and it is here that our choice of the path-sampling distribution $\hat\mu$ comes into play. Indeed, under this conditioning, the portions of $L$ preceding and following month $m$ are independent of one another, a property we exploit in establishing the next claim, whose proof is provided in Appendix~\ref{app:gap_deletion}.

\begin{claim} \label{clm:gap_deletion}
Let $C=(C_1,\ldots,C_M)$ be a collection of nonempty sets $C_m \subseteq B_m$, and let $m$ be a month for which $|C_m| \geq 2$. Then, there exists a day $d \in C_m$ such that, letting $C^-$ be the collection obtained by removing $d$ from $C_m$, we have $\exsubpar{L \sim \hat\mu}{R_{C^-}(L)-R_C(L) | m \in L} \leq \frac{1}{4}$.
\end{claim}

Now, let us remove from $C_m$ the day supplied by Claim~\ref{clm:gap_deletion}, with $C^-$ standing for the updated collection. Then, the resulting increase in the expected number of weak rises is
\begin{align}
\exsub{L \sim \hat\mu}{R_{C^-}(L)-R_C(L)}
~~&=~~ \prsub{L \sim \hat\mu}{m \in L}
\cdot \exsub{L \sim \hat\mu}{ \left. R_{C^-}(L)-R_C(L) \right| m \in L} \nonumber \\
&\leq~~ \frac{D}{M} \cdot \frac{1}{4} ~~=~~ K_0. \label{eqn:remove_day_inc}
\end{align}
Here, the first equality holds since $R_{C^-}(L)=R_C(L)$ for every list $L$ in which month $m$ does not appear, whereas the inequality follows from Claim~\ref{clm:gap_deletion} and the fact that $\prsubpar{L \sim \hat\mu}{m \in L} = \frac{D}{M}$, as observed in Section~\ref{subsec:gap_instance}.

We proceed by repeating this argument until a single day $\Psi(m)$ remains in each set $C_m$. Clearly, $\Psi(m) \in B_m$ for every month $m \in [M]$, and since we started with $C_m=B_m$ and ended with $C_m=\{\Psi(m)\}$, the overall number of days removed throughout this procedure is precisely $\sum_{m \in [M]} (|B_m|-1) = |S|-M$. Finally, since initially $R_C(L)=R_B(L)$ and at the end of this procedure $R_C(L)=R_\Psi(L)$ for every item $L$, summing inequality~\eqref{eqn:remove_day_inc} over all $|S|-M$ removals yields $\exsubpar{L \sim \hat\mu}{R_\Psi(L)} - \exsubpar{L \sim \hat\mu}{R_B(L)} \leq K_0 \cdot (|S|-M)$, as required.
\end{proof}

\paragraph{Conclusion.} Let $\Psi:[M]\to[D]$ be the marking supplied by Lemma~\ref{lem:gap_deletion}. Since this function is common to all items, we can now exploit the guarantee established in Section~\ref{subsec:gap_instance} to obtain 
\begin{equation} \label{eqn:conclude_int_OPT_0}
\exsub{L \sim \hat\mu}{R_B(L)}
~~\geq~~ \exsub{L \sim \hat\mu}{R_\Psi(L)}
- K_0 \cdot (|S|-M) ~~\geq~~ \frac{D-1}{2} - K_0 \cdot (|S|-M).    
\end{equation}
Consequently, the combined cost of all joint orders and item orders in our schedule is
\begin{align}
K_0 \cdot |S| + \sum_{L \in {\cal L}} K_L \cdot |A_L|
~~&\geq~~ K_0 \cdot |S|
+ \sum_{L \in {\cal L}} K_L \cdot (|L|+R_B(L)) \label{eqn:conclude_int_OPT_1} \\
&=~~ K_0 \cdot |S| + \exsub{L \sim \hat\mu}{|L|}
+ \exsub{L \sim \hat\mu}{R_B(L)} \label{eqn:conclude_int_OPT_2} \\
&\geq~~ K_0 \cdot |S| + D + \frac{D-1}{2}
- K_0 \cdot (|S|-M) \label{eqn:conclude_int_OPT_3} \\
&=~~ K_0 M + \frac{3D-1}{2} \nonumber \\
&=~~ \frac{7D}{4}-\frac{1}{2}. \label{eqn:conclude_int_OPT_4}
\end{align}
Here, inequality~\eqref{eqn:conclude_int_OPT_1} follows from Lemma~\ref{lem:gap_extra_orders}, stating that $|A_L| \geq |L| + R_B(L)$, for every item $L \in {\cal L}$. Equality~\eqref{eqn:conclude_int_OPT_2} holds since $K_L = \hat\mu(\{L\})$ for every item $L$. Inequality~\eqref{eqn:conclude_int_OPT_3} follows from the preceding lower bound~\eqref{eqn:conclude_int_OPT_0} on $\exsubpar{L \sim \hat\mu}{R_B(L)}$ and the fact that $\exsubpar{L \sim \hat\mu}{|L|}=D$, as shown in Section~\ref{subsec:gap_instance}. Finally, equality~\eqref{eqn:conclude_int_OPT_4} is obtained by recalling that  $K_0=\frac{D}{4M}$. Minimizing over all feasible schedules leads to the desired integral bound $\OPT(I_D) \geq \frac{7D}{4}-\frac{1}{2}$.

\subsection{Proof of Lemma~\ref{lem:ordering}} \label{subsec:lem_ordering}

\paragraph{Construction.} Let \(s=4D^3\) and \(M=D^s\). Starting at level $\lambda = 0$ from a single interval \([M]\) that contains all months, we recursively divide each interval into \(D\) consecutive children of equal size. As a result, at each level \(\lambda\), there are \(D^\lambda\) intervals of size \(D^{s-\lambda}\), up to level \(s\), which consists of singletons. With this decomposition in place, we sample an increasing list of months $L = (\ell_1, \ldots, \ell_D)$ as follows:
\begin{itemize}
    \item Draw a level \(\Lambda\) uniformly from \(\{0,\ldots,s-1\}\).
    
    \item Draw an interval \(I\) uniformly from the $D^\Lambda$ intervals at this level. 

    \item Letting \(I_1,\ldots,I_D\) be its children in left-to-right order, draw one month \(\ell_j\) uniformly from each \(I_j\), independently across children. The child order ensures that \(\ell_1<\cdots<\ell_D\).
\end{itemize}
Let \(\mu\) denote the distribution of the resulting list. Since every draw described above is uniform on a finite set, \(\mu(\{L\})\) is rational for every \(L\in\mathcal L_{M,D}\).

\paragraph{Property 2: $\prsubpar{L \sim \mu}{m\in L}=\frac{D}{M}$, for every month \(m\in[M]\).} Fixing any month \(m\in[M]\), at each level $\lambda$, exactly one interval out of $D^\lambda$ contains \(m\). If it is selected, the child containing \(m\) has \(D^{s-\lambda-1}\) months overall. Hence, 
\[ \prsub{L \sim \mu}{m\in L | \Lambda = \lambda} ~~=~~ \frac{1}{D^\lambda} \cdot \frac{1}{D^{s-\lambda-1}} ~~=~~ \frac{D}{D^s} ~~=~~ \frac{D}{M}, \]
and upon averaging over $\Lambda$, we have $\prsubpar{L \sim \mu}{m\in L}=\frac{D}{M}$.

\paragraph{Property 3: $\exsubpar{L \sim \mu}{R_\Psi(L)}\ge \frac{D-1}{2}$, for every function \(\Psi:[M]\to[D]\).} Let \(\Psi:[M]\to[D]\) be some marking function. For each interval \(H\) in the tree and day $d \in [D]$, let \(p_{H,d} = \frac{ 1 }{ |H|} \cdot  |\{m\in H:\Psi(m)=d\}|\) be the proportion of $d$-marked months in $H$. The vector \( p_{H} = (p_{H,d})_{d \in [D]} \) is the label distribution of a uniform choice  in \(H\). Conditional on \(I\), the sampled day labels $\Psi(\ell_1), \ldots, \Psi(\ell_D)$ are independent with laws \( p_{I_1}, \ldots, p_{I_D} \). The next claim shows that the conditional expected number of weak rises can fall below $\frac{D-1}{2} \cdot (1 + \frac1D)$ by at most half the sum of their \(\ell_1\)-distances from \(p_I\).

\begin{claim} \label{clm:ordering-tree-conditional}
$\exsubpar{L \sim \mu}{R_\Psi(L) | I} \ge \frac{D-1}{2} \cdot (1 + \frac1D) - \frac12 \cdot \sum_{j \in [D]} \| p_{I_j}-p_I \|_1$.
\end{claim}
\begin{proof}
Conditional on $I$, suppose $\Psi_1, \ldots, \Psi_D$ are independently drawn day labels with common law $p_I$. For any two distinct indices, ${d_1}$ and ${d_2}$, we have $\prpar{ \Psi_{d_1} <  \Psi_{d_2} | I} = \prpar{ \Psi_{d_2} <  \Psi_{d_1} | I}$ by symmetry, and therefore,
\begin{align*}
\pr{ \Psi_{d_1} \leq  \Psi_{d_2} | I} ~~&=~~ \frac{1}{2} \cdot \left( 1 + \pr{ \Psi_{d_1} = \Psi_{d_2} |I} \right) \\
&=~~ \frac{1}{2} \cdot \left( 1 + \sum_{d \in [D]} (p_{I,d})^2 \right) \\
&\geq~~ \frac{1}{2} \cdot \left( 1 + \frac{1}{D} \right),
\end{align*}
where the inequality above holds since $D \cdot \sum_{d \in [D]} (p_{I,d})^2 \geq  (\sum_{d \in [D]} p_{I,d})^2 = 1$ by Cauchy--Schwarz. Applying this bound to each pair of consecutive draws, we obtain $\sum_{j \in [D-1]} \prpar{\Psi_j\le \Psi_{j+1} | I} \ge \frac{D-1}{2} \cdot (1+\frac1D)$, where the left-hand side is the conditional expected number of weak rises when all \(D\) days are drawn independently from \(p_I\).

On the other hand, conditional on \(I\), the marked days \(\Psi(\ell_1),\ldots,\Psi(\ell_D)\) of the sampled list $L$ are independent with respective laws \(p_{I_1},\ldots,p_{I_D}\). We therefore replace the common law \(p_I\) by the corresponding child law one coordinate at a time, keeping the draws independent conditional on \(I\). Consider the replacement at position \(j\). When  the days at all other positions are fixed, let \(\rho(d)\) be the overall number of weak rises when the day at position \(j\) is \(d\). Increasing \(d\) can gain at most one weak rise in the comparison with its left neighbor and can lose at most one weak rise in the comparison with its right neighbor. Since these changes have opposite signs, the total number of weak rises changes by at most one. Thus, $\max_{d\in[D]} \rho(d)-\min_{d\in[D]} \rho(d)\le 1$. Let \(c\) be the midpoint of this range, so that \(| \rho(d)-c| \leq \frac{1}{2}\) for every \(d\in[D]\). With these observations, replacing the law at position \(j\) changes the expected number of weak rises in absolute value by at most
\begin{align*}
\left|\sum_{d\in[D]}\left(p_{I_j,d}-p_{I,d}\right) \cdot \rho(d)\right|
~~&=~~\left|\sum_{d\in[D]}\left(p_{I_j,d}-p_{I,d}\right) \cdot (\rho(d)-c)\right| \\
&\le~~ \frac12 \cdot \sum_{d\in[D]}\left|p_{I_j,d}-p_{I,d}\right| \\
&=~~ \frac12 \cdot \left\|p_{I_j}-p_I\right\|_1.
\end{align*}
This bound holds for every fixed choice of the other days, implying that it also holds after averaging over them. By summing these possible decreases over all \(D\) replacements, we indeed get
\[
\exsubpar{L\sim\mu}{R_\Psi(L)| I}
~~\ge~~
\frac{D-1}{2} \cdot \left(1+\frac1D\right)
-\frac12 \cdot \sum_{j\in[D]} \left\| p_{I_j} - p_I \right\|_1. \qedhere \] 
\end{proof}

The loss in Claim~\ref{clm:ordering-tree-conditional} depends on the \(\ell_1\)-distances between the label distribution of \(I\) and those of its children. The next claim shows that, after averaging over the sampled level and the interval \(I\) at that level, the sum of the corresponding squared \(\ell_2\)-distances is at most \( \frac{ D }{ s }\).

\begin{claim} \label{clm:ordering_item2_boundL2}
$\expar{\sum_{j\in[D]}\|p_{I_j}-p_I\|_2^2} \leq \frac{ D }{ s }$.
\end{claim}
\begin{proof}
We first relate the label distribution $p_I$ of the tree interval $I$ to those of its children \(I_1,\ldots,I_D\). Specifically, since the latter intervals are of uniform length, \(p_I=\frac1D \cdot \sum_{j\in[D]}p_{I_j}\). Consequently,
\[
\frac1D \cdot \sum_{j\in[D]}\left\|p_{I_j}-p_I\right\|_2^2
~~=~~
\frac1D \cdot \sum_{j\in[D]}\left\|p_{I_j}\right\|_2^2-\|p_I\|_2^2.
\]
For every \(0 \leq \lambda \leq s\), letting $H_1, \ldots, H_{D^\lambda}$ be the intervals at level \(\lambda\), we define \(V_\lambda = \frac{ 1 }{ D^\lambda} \cdot \sum_{i \in [D^\lambda]} \|p_{H_i}\|_2^2\). Conditional on \(\Lambda=\lambda\), the interval \(I\) is uniform over $H_1, \ldots, H_{D^\lambda}$. In addition, since each interval at level \(\lambda+1\) has exactly one parent, a uniformly chosen child of \(I\) is uniform over the \(D^{\lambda+1}\) intervals at level \(\lambda+1\). Therefore, 
\[ \ex{\frac1D \cdot \sum_{j\in[D]}\left\|p_{I_j}-p_I\right\|_2^2 \middle| \Lambda=\lambda}
~~=~~ V_{\lambda+1}-V_\lambda. \]
Finally, by averaging over the uniform choice of \(\Lambda\),
\[
\ex{\frac1D \cdot \sum_{j\in[D]}\left\|p_{I_j}-p_I\right\|_2^2}
~~=~~
\frac1s \cdot \sum_{\lambda=0}^{s-1}(V_{\lambda+1}-V_\lambda)
~~=~~
\frac{V_s-V_0}{s}
~~\le~~ \frac1s,
\]
where the inequality above holds since \(V_s=1\), as the label distribution of any interval $H$ at level $s$ (consisting of a single month) assigns probability $1$ to a single day, implying that $\|p_{H}\|_2 = 1$.
\end{proof}

We are now ready to obtain the desired lower bound on $\exsubpar{L \sim \mu}{R_\Psi(L)}$. For this purpose, taking expectations in Claim~\ref{clm:ordering-tree-conditional} yields
\begin{align}
\exsub{L \sim \mu}{R_\Psi(L)} ~~&\ge~~ \frac{D-1}{2} \cdot \left( 1 + \frac1D \right) - \frac12 \cdot \ex{ \sum_{j \in [D]} \left\| p_{I_j}-p_I \right\|_1 } \nonumber \\
~~&\ge~~ \frac{D-1}{2} \cdot \left( 1 + \frac1D \right) - \frac{D}{2} \cdot \sqrt{ \ex{\sum_{j \in [D]} \left\| p_{I_j}-p_I \right\|_2^2 } } \label{eqn:ordering_item2_0}  \\
~~&\ge~~ \frac{D-1}{2} \cdot \left( 1 + \frac1D \right) - \frac{D}{2} \cdot \sqrt{ \frac{ D }{ s } } \label{eqn:ordering_item2_1} \\
~~&=~~ \frac{D-1}{2} \cdot \left( 1 + \frac1D \right) - \frac{1}{4} \label{eqn:ordering_item2_2} \\
~~&\geq~~ \frac{D-1}{2} . \label{eqn:ordering_item2_3}
\end{align}
Here, to arrive at inequality~\eqref{eqn:ordering_item2_0}, we apply Cauchy--Schwarz to the \(D^2\) coordinate differences \(p_{I_j,d}-p_{I,d}\) and then apply Jensen's inequality to the square root. Inequality~\eqref{eqn:ordering_item2_1} follows from Claim~\ref{clm:ordering_item2_boundL2}. Equality~\eqref{eqn:ordering_item2_2} is obtained by substituting \(s=4D^3\). Finally, inequality~\eqref{eqn:ordering_item2_3} holds since $D \geq 2$.

%% file: TEX-Appendix.tex
\section{Additional Proofs}

\subsection{Proof of Lemma~\ref{lem:fixed-wait}} \label{app:proof_lem_fixed-wait}

\paragraph{The expected number of marks.} For any $0\leq u\leq v$, let $N(u,v)$ denote the number of marks falling in the interval $(u,v]$. We begin by showing that $\expar{N(0,x)}= \frac{ x }{ \mu }$ for every $x\geq 0$. To this end, letting $G_0=0$ and $G_j=\sum_{k=1}^j\Delta_k$ for every $j\geq 1$, recall that the location of our $j$-th mark is given by $M_j=D_0+G_{j-1}$. Now, suppose we partition the positive real line into successive intervals $(G_{j-1},G_j]$, letting $L_j(x)$ denote the length of the portion of the $j$-th interval contained in $(0,x]$. The key observation is that
\begin{equation} \label{eqn:CDF_Mj}
\pr{M_j\leq x} ~~=~~ \frac{\expar{L_j(x)}}{\mu} .    
\end{equation}

To justify this identity, suppose that $G_{j-1}=g$. Clearly, when $g\geq x$, the $j$-th mark falls strictly to the right of $x$ almost surely, and we have $L_j(x)=0$. On the other hand, when $g<x$, the $j$-th mark falls in $(0,x]$ precisely when $D_0\leq x-g$. At the same time, out of the interval $(G_{j-1},G_j]$, whose length is $\Delta_j$, the portion contained in $(0,x]$ is of length $\min\{\Delta_j,x-g\}$. Consequently, recalling that both $D_0$ and $\Delta_j$ are independent of $G_{j-1}$, we have
\[ \pr{M_j\leq x | G_{j-1}=g}
    ~~=~~ F_{D_0}(x-g)
    ~~=~~ \frac{\expar{\min\{\Delta_j,x-g\}}}{\mu}~~=~~ \frac{\expar{L_j(x)| G_{j-1}=g}}{\mu} , \]
where the second equality follows from~\eqref{eq:forward}. Averaging over $G_{j-1}$ establishes the desired observation~\eqref{eqn:CDF_Mj}.

Now, since the intervals $(G_{j-1},G_j]$ partition the positive real line, we have $\sum_{j\geq 1}L_j(x)=x$ for every realization of the gaps. Therefore,
\[
    \ex{N(0,x)}
    ~~=~~ \sum_{j\geq 1}\pr{M_j\leq x}
    ~~=~~ \frac{1}{\mu}\cdot\ex{\sum_{j\geq 1}L_j(x)}
    ~~=~~ \frac{x}{\mu} .
\]
In turn, $\expar{N(p,p+h)} = \expar{N(0,p+h)} -\expar{N(0,p)} = \frac{ h }{ \mu }$, proving the first claim.

\paragraph{The distance to the next mark.} Let us first notice that $\{ D_p\leq h \}$ is exactly the event of having at least one mark in $(p,p+h]$. To compute its probability, note that $M_j$ is the last mark in this interval precisely when $p<M_j\leq p+h$ and $M_j+\Delta_j>p+h$. Equivalently, we require that $p+h-\min\{\Delta_j,h\} < M_j \leq p+h$. Now, let $\Delta'$ be a copy of $\Delta$, drawn independently of the entire sequence of marks. Since the gap $\Delta_j$ is independent of $M_j$ for every $j\geq 1$, we may replace $\Delta_j$ by $\Delta'$ when computing the probability that $M_j$ is the last mark in our interval. Consequently,
\begin{align}
    \pr{D_p\leq h}
    &~~=~~ \sum_{j\geq 1}\pr{p+h-\min\{\Delta_j,h\}<M_j\leq p+h} \nonumber \\
    &~~=~~ \sum_{j\geq 1}\pr{p+h-\min\{\Delta',h\}<M_j\leq p+h} \nonumber\\
    &~~=~~ \ex{N(p+h-\min\{\Delta',h\},p+h)} \label{eqn:lem_fixed-wait_1} \\
    &~~=~~ \ex{\ex{ \left. N(p+h-\min\{\Delta',h\},p+h) \right| \Delta'}} \nonumber \\
    &~~=~~ \ex{\frac{\min\{\Delta',h\}}{\mu}} \label{eqn:lem_fixed-wait_2} \\
    & ~~=~~ F_{D_0}(h) . \label{eqn:lem_fixed-wait_3} 
\end{align}
To better understand equality~\eqref{eqn:lem_fixed-wait_1}, note that upon replacing $\Delta_j$ by $\Delta'$, we are utilizing one and the same random variable for every $j\geq 1$. However, we are now counting the expected number of marks falling in the common interval $(p+h-\min\{\Delta',h\},p+h]$. Equality~\eqref{eqn:lem_fixed-wait_2} follows from the first claim of this lemma, since $\Delta'$ is independent of the entire sequence of marks. Finally, equality \eqref{eqn:lem_fixed-wait_3} is obtained by recalling that $\Delta'$ and $\Delta$ are identically distributed and by applying~\eqref{eq:forward}.

\subsection{Proof of Claim~\ref{clm:modified_LS_short}}
\label{app:proof_clm_modified_LS_short}

Consider an arbitrary set of ordering periods $Q\subseteq\T$. How can we utilize these orders to construct a calendar $A_i\subseteq S$ that meets every original service interval $U$ for which $Q$ meets the shortened interval $I_U$? To this end, we first discard all orders in $Q$ meeting no shortened interval, denoting the remaining set of ordering periods by $Q^-$. For each period $s\in Q^-$, we postpone the corresponding order to the first warehouse date $\rho(s)$ on or after $s$, namely, $\rho(s) = \min\{s'\in S:s'\geq s\}$. To see why such a date necessarily exists, consider any service interval $U=[r,t]$ for which $s\in I_U$. Since $I_U=[r,b_U]$ and $b_U\in S$, we have $r \leq s \leq \rho(s) \leq b_U \leq t$, and the postponed order still meets $U$. Moreover, since $\rho(s)$ depends only on $s$ and the warehouse calendar $S$, the same postponement simultaneously works for all service intervals $U$ for which $s\in I_U$.

Consequently, letting $A_i=\{\rho(s):s\in Q^-\}$ be the resulting item calendar, we have $|A_i|\leq |Q^-|\leq |Q|$. In addition, for every service interval $U\in\U_i$, whenever $Q\cap I_U\neq\emptyset$, we have $A_i\cap U\neq\emptyset$. Equivalently, every original service interval missed by $A_i$ corresponds to a shortened interval missed by $Q$. Hence,
\[ \OPT_i^{\rm LS}(S)
    ~~\leq~~ \sum_{t\in\D_i}H^i_{t,t}
        +K_i\cdot |A_i|
        +\sum_{\substack{U\in\U_i:\\ A_i\cap U=\emptyset}}\pi_U^i
    ~~\leq~~ \sum_{t\in\D_i}H^i_{t,t}
        +K_i\cdot |Q|
        +\sum_{\substack{U\in\U_i:\\ Q\cap I_U=\emptyset}}\pi_U^i , \]
and the claim follows by minimizing the right-hand side over all $Q\subseteq\T$.

\subsection{Proof of Claim~\ref{clm:charge-observation}}
\label{app:proof-charge-observation}

Let us fix a service interval $U=[r,t]\in\U_i$ and suppose that we have just observed $v_U=M_j$. We remind the reader that, letting $k$ be the position of $U$ in our order of interval examination, its charge is given by $c_U^i=P_k^i-P_{k-1}^i$. Here, for every $\kappa=0,\ldots,N$, we denote by $P_\kappa^i$ the minimum combined cost of placing orders and paying penalties for missed shortened intervals when accounting only for $U_1,\ldots,U_\kappa$. When $M_j>X_t$, we already know that $I_U=\emptyset$, in which case $c_U^i=\pi_U^i$, and we therefore assume from this point on that $M_j\leq X_t$. How can we determine both $P_{k-1}^i$ and $P_k^i$ when the right endpoints of some of the corresponding shortened intervals may still depend on the location of $M_{j+1}$? 

\paragraph{Which intervals precede $U$?} First, given $M_1,\ldots,M_j$, we already know the position $k$ of $U$. To verify this claim, recall that for every service interval $V=[r',t']\in\U_i$, its observation mark $v_V$ is the first mark strictly to the right of $p_V=\max\{X_{r'-1},X_{t'}-1\}$. Consequently, $v_V\leq M_j$ if and only if $p_V<M_j$. Thus, we can identify all service intervals whose observation marks occur no later than $M_j$ and determine the observation mark of each such interval. Since we examine these intervals in nondecreasing order of their observation marks, breaking ties by increasing $t'$ and then by increasing $r'$, we know precisely which intervals precede $U$.

\paragraph{Where can we place orders?} Let $s=\tau(M_j)$ be the period whose corresponding segment contains $M_j$. We claim that, in computing both $P_{k-1}^i$ and $P_k^i$, we can restrict ourselves to placing orders in periods $1,\ldots,s$ without increasing either minimum. To see why, consider any of the first $k$ service intervals $V=[r',t']$. Since $v_V\leq M_j$, we have $X_{r'-1} \leq p_V < v_V \leq M_j \leq X_{s}$, implying that $r'\leq s$. In other words, each of the first $k$ shortened intervals, whenever nonempty, starts no later than period $s$. Consequently, any such interval met by an order strictly after period $s$ is necessarily met by an order in period $s$ as well. Thus, starting with a minimizer for either problem, we can move all orders occurring strictly after period $s$ to this period, continuing to meet every previously met interval without increasing the number
of orders.

\paragraph{How much do we know about the shortened intervals?} Given the preceding observation, in order to determine both minima, it suffices to identify the intersection $I_V\cap[1,s]$ for each of the first $k$ service intervals $V=[r',t']$. For this purpose, we distinguish between two cases:
\begin{itemize}
    \item \emph{When $v_V<M_j$}, we have already observed the mark immediately following $v_V$. Consequently, we know $I_V$ in its entirety.

    \item \emph{When $v_V=M_j$}, we have $I_V=\emptyset$ if $M_j>X_{t'}$. Otherwise, the observation mark $M_j$ itself provides us with a warehouse date $s$ in $V$. Thus, regardless of whether the next mark $M_{j+1}$ allows us to extend $I_V$ beyond period $s$, we have $I_V\cap[1,s]=[r',s]$.
\end{itemize}
It follows that both $P_{k-1}^i$ and $P_k^i$ are completely determined by $M_1,\ldots,M_j$, implying that the same holds for their difference $c_U^i=P_k^i-P_{k-1}^i$.

\subsection{Proof of Claim~\ref{clm:nested-charges}}\label{app:proof-nested-charges}

Let us fix an index $k$ and suppose that, among the shortened intervals contained in $I_{U_k}$ and examined prior to $U_k$, at least one was charged less than its penalty. To show that $c_{U_k}^i=0$, since $P_k^i\geq P_{k-1}^i$, it suffices to establish the reverse inequality. For this purpose, let $j$ be the {last} index prior to $k$ for which $I_{U_j}\subseteq I_{U_k}$ and $c_{U_j}^i<\pi_{U_j}^i$. Consider a minimizer $Q$ for $P_j^i$. Why must $Q$ meet $I_{U_j}$? Otherwise, its cost for the first $j$ intervals would be at least $P_{j-1}^i+\pi_{U_j}^i$, whereas $P_j^i=P_{j-1}^i+c_{U_j}^i<P_{j-1}^i+\pi_{U_j}^i$. In particular, $I_{U_j}$ is nonempty and $Q$ meets $I_{U_k}$ as well.

How much would we pay if we were to retain the same set of orders $Q$ while accounting for the remaining intervals up to and including $U_k$? To answer this question, for any $j<\kappa<k$, we consider two cases: 
\begin{itemize}
    \item \emph{When $I_{U_\kappa}\subseteq I_{U_k}$}, since $\kappa>j$, by our choice of $j$ we cannot have $c_{U_\kappa}^i<\pi_{U_\kappa}^i$. Consequently, recalling that $c_{U_\kappa}^i\leq\pi_{U_\kappa}^i$, we must have $c_{U_\kappa}^i=\pi_{U_\kappa}^i$. Thus, if $Q$ misses $I_{U_\kappa}$, the penalty we incur is precisely the charge of $U_\kappa$.
    
    \item \emph{When $I_{U_\kappa}$ is not contained in $I_{U_k}$}, we claim that $I_{U_\kappa}$ contains $I_{U_j}$. Indeed, by the ordering of right endpoints established in Section~\ref{sec:sharing}, we have $b_{U_j}\leq b_{U_\kappa}\leq b_{U_k}$. Thus, the only way for $I_{U_\kappa}$ to extend outside $I_{U_k}$ is to start strictly before $I_{U_k}$. Since $I_{U_j}\subseteq I_{U_k}$, it follows that $I_{U_\kappa}$ starts before $I_{U_j}$ and ends no earlier than $I_{U_j}$. Consequently, $Q$ meets $I_{U_\kappa}$.
\end{itemize}
In either case, the additional cost incurred by $Q$ for $U_\kappa$ is at most $c_{U_\kappa}^i$. Recalling that $Q$ meets $I_{U_k}$, we conclude that $P_k^i \leq P_j^i+\sum_{\kappa=j+1}^{k-1}c_{U_\kappa}^i = P_{k-1}^i$. 

\subsection{Proof of Claim~\ref{clm:mark-savings}}
\label{app:proof-mark-savings}

Since $g_q(D_0,\ell)\leq q$ for every realization of $D_0$, we have $\expar{g_q(D_0,\ell) \cdot \ind \{ D_0\leq\ell \}} \geq \expar{ g_q(D_0,\ell) } - q \cdot \prpar{ D_0>\ell }$. Thus, in order to establish the desired claim, it suffices
to show that $\expar{ g_q(D_0,\ell) } \geq \mu \cdot \prpar{D_0>\ell}$. Moreover, according to Section~\ref{sec:random-variables}, we know that  $\prpar{D_0 \leq \ell}=  \frac{\expar{\min\{\Delta,\ell\}}}{\mu}$ and $\mu=\expar{\Delta}$, implying that $\mu\cdot\prpar{D_0>\ell} = \mu-\expar{\min\{\Delta,\ell\}} = \expar{[\Delta-\ell]^+}$. Consequently, it remains to show that $\expar{ g_q(D_0,\ell) } \geq \expar{[\Delta-\ell]^+}$.

To this end, let us first compare the distributions of $D_0+1-\mu$ and $\Delta$. Specifically, for every $x\in[\ell,1]$, we observe that
\[ \pr{D_0+1-\mu\leq x} ~~=~~ \frac{\ex{\min\{\Delta,x-(1-\mu)\}}}{\mu} ~~\leq~~ \frac{x-(1-\mu)}{\mu} ~~\leq~~ 1+\ln x ~~=~~ \pr{\Delta\leq x} . \]
Here, the first equality follows by applying the previously mentioned expression for the cumulative distribution function of $D_0$, observing that $x\geq\ell\geq 1-q\geq 1-\mu$. To obtain the second inequality, we observe that the function $1+\ln x$ is concave over $[1-\mu,1]$ and therefore lies above the chord connecting $(1-\mu,0)$ and $(1,1)$, whose value at $x$ is precisely $\frac{x-(1-\mu)}{\mu}$. The last equality follows by recalling from Section~\ref{sec:random-variables} that $\prpar{\Delta\leq x}=1+\ln x$ for every $x\in[\frac{1}{e},1] = [1-\mu,1]$.

Finally, $g_q(D_0,\ell) = \min\{q,[D_0+1-\mu-\ell]^+\}$ is precisely the length of the portion of $(\ell,\ell+q]$ lying to the left of $D_0+1-\mu$. Similarly, $[\Delta-\ell]^+$ is the length of the portion of $(\ell,1]$ lying to the left of $\Delta$. Since $\ell+q\geq 1$, we conclude that
\begin{align*}
    \ex{g_q(D_0,\ell)}
    &~~=~~ \int_\ell^{\ell+q}\pr{D_0+1-\mu>x} dx \\
    &~~\geq~~ \int_\ell^1\pr{D_0+1-\mu>x} dx  ~~\geq~~ \int_\ell^1\pr{\Delta>x} dx ~~=~~ \ex{[\Delta-\ell]^+}.
\end{align*}
Here, both equalities follow by applying the tail formula for expectations. The first inequality holds since $\ell+q\geq 1$, whereas the second follows from our preceding comparison of the two distributions, completing the proof of Claim~\ref{clm:mark-savings}.

\subsection{Proof of Claim~\ref{clm:gap_deletion}} \label{app:gap_deletion}

Let us consider an arbitrary collection $C=(C_1,\ldots,C_M)$ of nonempty sets $C_m \subseteq B_m$ and a month $m$ for which $|C_m| \geq 2$. Picking any two days $a < b$ out of $C_m$, we will show that one of these days satisfies the desired claim.

\paragraph{Fixing the choice of day in month $m$.} For the time being, let us fix an arbitrary list $L=(\ell_1,\ldots,\ell_k)$ containing month $m$, and let $j$
be the index for which $\ell_j=m$. In computing $R_C(L)$, we wish to choose a day $d_{\kappa} \in C_{\ell_{\kappa}}$ for each ${\kappa} \in [k]$ so as to minimize the number of weak rises in the sequence $d_1,\ldots,d_k$. To understand how removing a day from $C_m$ affects this minimum, let us first determine the minimum number of weak rises attainable when we are required to choose a particular day $d \in C_m$ in month $m$. To this end, we consider the following minimization problems:
\begin{itemize}
    \item \textit{The prefix problem}. On the portion $(\ell_1,\ldots,\ell_j)$ of our list, we choose a day in each of the months preceding $m$ so as to minimize the number of weak rises in $d_1,\ldots,d_{j-1},d$. Denoting this minimum by $P_d$, we have
    \[
        P_d ~~=~~ \min_{\substack{d_{\kappa} \in C_{\ell_{\kappa}},\, 1 \leq {\kappa} \leq j: \\ d_j = d}} \left| \left\{ 1 \leq {\kappa} < j : d_{\kappa} \leq d_{{\kappa}+1} \right\} \right| .
    \]
    
    \item \textit{The suffix problem}. Similarly, on the portion $(\ell_j,\ldots,\ell_k)$ of our list, we choose a day in each of the months following $m$ so as to minimize the number of weak rises in $d,d_{j+1},\ldots,d_k$. Denoting this minimum by $Q_d$, we have
    \[
        Q_d ~~=~~ \min_{\substack{d_{\kappa} \in C_{\ell_{\kappa}},\, j \leq {\kappa} \leq k: \\ d_j = d}} \left| \left\{ j \leq {\kappa} < k : d_{\kappa} \leq d_{{\kappa}+1} \right\} \right|  .
    \]
\end{itemize}

Any choice of days for the list $L=(\ell_1,\ldots,\ell_k)$ with $d_j=d$ has at least $P_d$ weak rises among the first $j-1$ comparisons and at least $Q_d$ weak rises among the remaining $k-j$ comparisons. Conversely, since optimal solutions to the two problems agree on the day chosen in their only common month, we can combine them to obtain precisely $P_d+Q_d$ weak rises on the entire list. Minimizing over all possible choices of day $d$ in month $m$, we obtain $R_C(L) = \min_{d \in C_m} \{ P_d + Q_d \}$. 

\paragraph{Comparing days $a$ and $b$.} Let us first compare $P_a$ and $P_b$, namely, the optimal values of the prefix problem when we are required to choose
day $a$ and day $b$ in month $m$, respectively. To this end, suppose that $j>1$ and consider any fixed choice of days $d_1,\ldots,d_{j-1}$ in the preceding months. Clearly, the sequences $d_1,\ldots,d_{j-1},a$ and $d_1,\ldots,d_{j-1},b$ differ only in their last entry, implying that only the last comparison may affect the difference between their numbers of weak rises. Since $a<b$, the latter sequence has one additional weak rise when $a<d_{j-1}\leq b$, and the two
sequences have the same number of weak rises otherwise. As these bounds hold for every choice of $d_1,\ldots,d_{j-1}$, they continue to hold upon minimizing over all such choices, implying that $P_a \leq P_b \leq P_a+1$. Along the same lines, let us compare $Q_a$ and $Q_b$, namely, the optimal values of the suffix problem when we are required to choose day $a$ and day $b$ in month $m$, respectively. To this end, suppose that $j<k$ and consider any fixed choice of days $d_{j+1},\ldots,d_k$ in the following months. The sequences $a,d_{j+1},\ldots,d_k$ and $b,d_{j+1},\ldots,d_k$ differ only in their first entry, implying that only the first comparison may affect the difference between their numbers of weak rises. Since $a<b$, the former sequence has one additional weak rise when $a \leq d_{j+1}<b$, and the two sequences have the same number of weak rises otherwise. Minimizing over all possible choices of $d_{j+1},\ldots,d_k$, we obtain $Q_b \leq Q_a \leq Q_b+1$. By observing that $P_a=P_b=0$ when $j=1$ and $Q_a=Q_b=0$ when $j=k$, we conclude that $P_b-P_a \in \{0,1\}$ and $Q_a-Q_b \in \{ 0,1\}$ for every list $L$ containing month $m$.

Let us now examine under what circumstances removing day $a$ from $C_m$ increases the minimum number of weak rises attainable on $L$. For this purpose, recalling that $R_C(L) = \min_{d \in C_m} \{ P_d + Q_d \}$,  removing day $a$ from $C_m$ leaves the optimal values of both the prefix and suffix problems unchanged for every $d \in C_m \setminus \{a\}$. Consequently, for the above minimum to increase, day $a$ must be its unique minimizer, implying in particular that $P_a+Q_a < P_b+Q_b$. We observe that since both $P_b-P_a$ and $Q_a-Q_b$ belong to $\{0,1\}$, this inequality is satisfied if and only if $P_a<P_b$ and $Q_a=Q_b$, in which case its difference is precisely $1$. Moreover, since day $b$ is still available to us upon removing day $a$, the minimum number of weak rises can increase by at most $1$. Along the same lines, removing day $b$ from $C_m$ can increase the minimum number of weak rises attainable on $L$ only when $P_a=P_b$ and $Q_b<Q_a$, and here as well, the resulting increase is at most $1$.

\paragraph{Choosing the day to remove.} Up until now, we have been considering an arbitrary fixed list $L$ containing month $m$. We are now interested in deciding which of the two days $a$ and $b$ to remove from $C_m$, keeping in mind that this decision has to be common to all items. For this purpose, suppose that $L$ is sampled according to $\hat\mu$, conditional on $m \in L$. In what follows, all probabilities are taken with respect to this conditional distribution.

Let $p = \prpar{P_a < P_b}$ be the probability that choosing day $a$ is strictly preferable to choosing day $b$ in the prefix problem, and let $q = \prpar{Q_b < Q_a}$ be the probability that choosing day $b$ is strictly preferable to choosing day $a$ in the suffix problem. The crucial observation is that these two events are independent. Indeed, by definition of the prefix problem, the optimal values $P_a$ and $P_b$ are entirely determined by the sequence of months preceding $m$ on our list. Similarly, by definition of the suffix problem, the optimal values $Q_a$ and $Q_b$ are entirely determined by the sequence of months following $m$. Now, recalling the sampling procedure of Section~\ref{subsec:gap_instance}, once we reach node $m$, the remainder of the path is sampled independently of how we reached this node. Consequently, conditional on $m \in L$, these two sequences of months are independent, implying in turn the desired independence of the events $\{ P_a<P_b \}$ and $\{Q_b<Q_a\}$. We proceed by considering two cases, depending on the relation between $p$ and $q$:
\begin{itemize}
    \item \textit{When $p \leq q$}: Here, we remove day $a$ from $C_m$. By our preceding discussion, this removal can increase the minimum number of weak rises attainable on $L$ only when $P_a<P_b$ and $Q_a=Q_b$. Recalling that $Q_b \leq Q_a$, we have $\prpar{Q_a=Q_b}=1-q$. Therefore, by the independence established above, the probability of such an increase is at most
    \begin{align*}
    \pr{P_a<P_b, Q_a=Q_b} ~~&=~~ \pr{P_a<P_b} \cdot \pr{Q_a=Q_b} \\
    & \qquad \qquad =~~ p \cdot (1-q) ~~\leq~~ p \cdot (1-p) ~~\leq~~ \frac{1}{4}  .
    \end{align*}

    \item \textit{When $q<p$}: In this case, we remove day $b$ from $C_m$. Here, the minimum number of weak rises can increase only when $P_a=P_b$ and $Q_b<Q_a$, an event whose probability is
    \begin{align*}
    \pr{P_a=P_b, Q_b<Q_a} ~~&=~~ \pr{P_a=P_b} \cdot \pr{Q_b<Q_a} \\
    &\qquad \qquad =~~ (1-p) \cdot q ~~\leq~~ (1-q) \cdot q ~~\leq~~ \frac{1}{4}  .
    \end{align*}
\end{itemize}
Finally, letting $C^-$ be the collection obtained by removing the day specified above, for every list $L$ containing month $m$, the difference $R_{C^-}(L)-R_C(L)$ belongs to $\{0,1\}$, as explained above. Since we have just shown that the conditional probability of this difference taking the value $1$ is at most $\frac{1}{4}$, it follows that $\exsubpar{L \sim \hat\mu}{R_{C^-}(L)-R_C(L) | m \in L} \leq \frac{1}{4}$, as desired.

%% file: BIB-JRP.bib
@article{ArkinJonejaRoundy1989,
  author  = {Arkin, Esther  and Joneja, Dev and Roundy, Robin},
  title   = {Computational Complexity of Uncapacitated Multi-Echelon Production Planning Problems},
  journal = {Operations Research Letters},
  volume  = {8},
  number  = {2},
  pages   = {61--66},
  year    = {1989}
}

@phdthesis{Raghavan86,
  author = {Raghavan, Prabhakar},
  title  = {Randomized Rounding and Discrete {Ham-Sandwich} Theorems:
            Provably Good Algorithms for Routing and Packing Problems},
  school = {University of California, Berkeley},
  year   = {1986}
}

@book{LyonsP16,
  author    = {Lyons, Russell and Peres, Yuval},
  title     = {Probability on Trees and Networks},
  series    = {Cambridge Series in Statistical and Probabilistic Mathematics},
  volume    = {42},
  publisher = {Cambridge University Press},
  address   = {New York},
  year      = {2016}
}

@incollection{barany1984uncapacitated,
  title={Uncapacitated lot-sizing: The convex hull of solutions},
  author={Barany, Imre and Van Roy, Tony and Wolsey, Laurence A.},
  booktitle={Mathematical Programming at Oberwolfach II},
  volume={22},
  pages={32-43},
  year={1984},
  publisher={Springer}
}

@article{bertsimas1999dependent,
  title={On dependent randomized rounding algorithms},
  author={Bertsimas, Dimitris and Teo, Chung-Piaw and Vohra, Rakesh},
  journal={Operations Research Letters},
  volume={24},
  number={3},
  pages={105-114},
  year={1999}
}

@inproceedings{ChatziafratisM23,
  author    = {Chatziafratis, Vaggos and Makarychev, Konstantin},
  title     = {Triplet reconstruction and all other phylogenetic {CSPs} are approximation resistant},
  booktitle = {Proceedings of the   64th IEEE Annual Symposium on Foundations of Computer Science},
  pages     = {253--284},
  year      = {2023}
}

@article{GuruswamiHMRC11,
  author  = {Guruswami, Venkatesan and H{\aa}stad, Johan and Manokaran, Rajsekar
             and Raghavendra, Prasad and Charikar, Moses},
  title   = {Beating the random ordering is hard: Every ordering {CSP} is approximation resistant},
  journal = {SIAM Journal on Computing},
  volume  = {40},
  number  = {3},
  pages   = {878--914},
  year    = {2011},
}

@inproceedings{BienkowskiEtAl2014,
  author    = {Bie{\'n}kowski, Marcin and Byrka, Jaros{\l}aw and Chrobak, Marek and Je{\.z}, {\L}ukasz and Nogneng, Dorian and Sgall, Ji{\v{r}}{\'{\i}}},
  title     = {Better Approximation Bounds for the Joint Replenishment Problem},
  booktitle = {Proceedings of the 25th Annual {ACM-SIAM} Symposium on Discrete Algorithms},
  pages     = {42--54},
  year      = {2014}
}

@article{BienkowskiEtAl2015,
  author  = {Bie{\'n}kowski, Marcin and Byrka, Jaros{\l}aw and Chrobak, Marek and Dobbs, Neil and Nowicki, Tomasz and Sviridenko, Maxim and {\'{S}}wirszcz, Grzegorz and Young, Neal E.},
  title   = {Approximation Algorithms for the Joint Replenishment Problem with Deadlines},
  journal = {Journal of Scheduling},
  volume  = {18},
  number  = {6},
  pages   = {545--560},
  year    = {2015}
}

@article{LeviRoundyShmoys2006,
  author  = {Levi, Retsef and Roundy, Robin O. and Shmoys, David B.},
  title   = {Primal-Dual Algorithms for Deterministic Inventory Problems},
  journal = {Mathematics of Operations Research},
  volume  = {31},
  number  = {2},
  pages   = {267--284},
  year    = {2006}
}

@article{LeviRoundyShmoysSviridenko2008,
  author  = {Levi, Retsef and Roundy, Robin and Shmoys, David and Sviridenko, Maxim},
  title   = {A Constant Approximation Algorithm for the One-Warehouse Multiretailer Problem},
  journal = {Management Science},
  volume  = {54},
  number  = {4},
  pages   = {763--776},
  year    = {2008}
}

@article{NonnerSouza2009,
  author  = {Nonner, Tim and Souza, Alexander},
  title   = {Approximating the Joint Replenishment Problem with Deadlines},
  journal = {Discrete Mathematics, Algorithms and Applications},
  volume  = {1},
  number  = {2},
  pages   = {153--173},
  year    = {2009}
}

@article{WagnerWhitin1958,
  author  = {Wagner, Harvey M. and Whitin, Thomson M.},
  title   = {Dynamic Version of the Economic Lot Size Model},
  journal = {Management Science},
  volume  = {5},
  number  = {1},
  pages   = {89--96},
  year    = {1958}
}

@article{Joneja1990,
  author  = {Joneja, Dev},
  title   = {The Joint Replenishment Problem: New Heuristics and Worst Case Performance Bounds},
  journal = {Operations Research},
  volume  = {38},
  number  = {4},
  pages   = {711--723},
  year    = {1990}
}

@article{RobinsonNarayananSahin2009,
  author  = {Robinson, Powell and Narayanan, Arunachalam and Sahin, Funda},
  title   = {Coordinated deterministic dynamic demand lot-sizing problem:
             A review of models and algorithms},
  journal = {Omega},
  year    = {2009},
  volume  = {37},
  number  = {1},
  pages   = {3--15}
}

@article{SuwondoYuliando2012,
  author  = {Suwondo, Endy and Yuliando, Henry},
  title   = {Dynamic lot-sizing problems: A review on model and efficient algorithm},
  journal = {Agroindustrial Journal},
  year    = {2012},
  volume  = {1},
  number  = {1},
  pages   = {36--49}
}

@article{KuikSalomonVanWassenhove1994,
  author  = {Kuik, Roelof and Salomon, Marc and van Wassenhove, Luk N.},
  title   = {Batching decisions: Structure and models},
  journal = {European Journal of Operational Research},
  year    = {1994},
  volume  = {75},
  number  = {2},
  pages   = {243--263}
}

@article{JansDegraeve2008,
  author  = {Jans, Raf and Degraeve, Zeger},
  title   = {Modeling industrial lot sizing problems: A review},
  journal = {International Journal of Production Research},
  year    = {2008},
  volume  = {46},
  number  = {6},
  pages   = {1619--1643}
}

@article{Zangwill1966,
  author  = {Zangwill, Willard I.},
  title   = {A Deterministic Multiproduct, Multi-Facility Production and Inventory Model},
  journal = {Operations Research},
  year    = {1966},
  volume  = {14},
  number  = {3},
  pages   = {486--507}
}

@article{Veinott1969,
  author  = {Veinott, Jr., Arthur F.},
  title   = {Minimum Concave-Cost Solution of {Leontief} Substitution Models of Multi-Facility Inventory Systems},
  journal = {Operations Research},
  year    = {1969},
  volume  = {17},
  number  = {2},
  pages   = {262--291}
}

@article{Kao1979,
  author  = {Kao, Edward P. C.},
  title   = {A Multi-Product Dynamic Lot-Size Model with Individual and Joint Set-up Costs},
  journal = {Operations Research},
  year    = {1979},
  volume  = {27},
  number  = {2},
  pages   = {279--289}
}

@article{Silver1979,
  author  = {Silver, Edward A.},
  title   = {Coordinated replenishments of items under time-varying demand: Dynamic programming formulation},
  journal = {Naval Research Logistics Quarterly},
  year    = {1979},
  volume  = {26},
  number  = {1},
  pages   = {141--151}
}

@article{BecchettiEtAl2009,
  author  = {Becchetti, Luca and Marchetti-Spaccamela, Alberto and
             Vitaletti, Andrea and Korteweg, Peter and Skutella, Martin
             and Stougie, Leen},
  title   = {Latency-Constrained Aggregation in Sensor Networks},
  journal = {ACM Transactions on Algorithms},
  year    = {2009},
  volume  = {6},
  number  = {1},
  pages   = {13:1--13:20}
}

@phdthesis{Iyogun1987,
  author  = {Iyogun, Paul Omolewa},
  title   = {Lower Bounds for Production/Inventory Problems by Cost Allocation},
  school  = {University of British Columbia},
  address = {Vancouver, BC, Canada},
  year    = {1987}
}

@article{FedergruenTzur1994,
  author  = {Federgruen, Awi and Tzur, Michal},
  title   = {The Joint Replenishment Problem with Time-Varying Costs and
             Demands: Efficient, Asymptotic and {$\epsilon$}-Optimal Solutions},
  journal = {Operations Research},
  volume  = {42},
  number  = {6},
  pages   = {1067--1086},
  year    = {1994}
}

@techreport{RoundyLeviShmoys2003,
  author      = {Roundy, Robin O. and Levi, Retsef and Shmoys, David B.},
  title       = {A Lower Bound on the Integrality Gap for a Strong {IP}
                 Formulation for the Joint Replenishment Problem},
  institution = {Department of Operations Research and Industrial Engineering,
                 Cornell University},
  type        = {Working paper},
  address     = {Ithaca, NY},
  year        = {2003}
}

@book{SimchiLeviChenBramel2014,
  author    = {Simchi-Levi, David and Chen, Xin and Bramel, Julien},  
  title = {The Logic of Logistics: Theory, Algorithms, and Applications
               for Logistics Management},
  edition   = {3rd},
  publisher = {Springer},
  year      = {2014}
}

@incollection{GrahlMinnerRothlauf2008,
  author    = {Grahl, J{\"o}rn and Minner, Stefan and Rothlauf, Franz},
  title     = {Decomposition of Dynamic Single-Product and Multi-product
               Lotsizing Problems and Scalability of {EDAs}},
  editor    = {Fink, Andreas and Rothlauf, Franz},
  booktitle = {Advances in Computational Intelligence in Transport,
               Logistics, and Supply Chain Management},
  series    = {Studies in Computational Intelligence},
  volume    = {144},
  pages     = {231--251},
  publisher = {Springer},
  year      = {2008}
}

@incollection{PochetWolsey2006,
  author    = {Pochet, Yves and Wolsey, Laurence A.},
  title     = {Multi-Item Single-Level Problems},
  booktitle = {Production Planning by Mixed Integer Programming},
  chapter   = {12},
  pages     = {369--393},
  publisher = {Springer},
  year      = {2006}
}

@incollection{BitranTirupati1993,
  author    = {Bitran, Gabriel R. and Tirupati, Devanath},
  title     = {Hierarchical production planning},
  editor    = {Graves, Stephen C. and Rinnooy Kan, A. H. G. and Zipkin, Paul H.},
  booktitle = {Logistics of Production and Inventory},
  series    = {Handbooks in Operations Research and Management Science},
  volume    = {4},
  chapter   = {10},
  pages     = {523--568},
  publisher = {North-Holland},
  year      = {1993}}

@article{PengWangWang2022,
  author  = {Peng, Lu and Wang, Lin and Wang, Sirui},
  title   = {A review of the joint replenishment problem from 2006 to 2022},
  journal = {Management System Engineering},
  year    = {2022},
  volume  = {1},
  note    = {Article 9}
}
